\documentclass[preprint,12pt,sort&compress]{elsarticle}

\usepackage{amssymb}
\usepackage{amsmath}
\usepackage{algorithm}
\usepackage{algpseudocode}
\usepackage{subcaption}
\usepackage{float}
\usepackage{xcolor}

\usepackage{booktabs}
\usepackage{booktabs,multirow}
\usepackage[table]{xcolor} 
\usepackage{multirow}
\usepackage{amsthm}
\newtheorem{lemma}{Lemma}
 \newtheorem{theorem}{Theorem}
 
 \theoremstyle{remark}  
\newtheorem{remark}{Remark}
 
\journal{Communications in Nonlinear Science and Numerical Simulation}

\usepackage[colorlinks=true, linkcolor=blue, citecolor=blue, urlcolor=blue]{hyperref}
\begin{document}

\begin{frontmatter}



\title{Fast balanced augmented Lagrangian method for a linearly constrained convex optimization problem}

\author[1]{Zhuo Li}
\ead{2446214677@qq.com} 

\author[1]{Cuijie Zhang\corref{cor1}}
\ead{cuijie_zhang@126.com} 

\cortext[cor1]{Corresponding author.}

\affiliation[1]{organization={College of Science},
             addressline={Civil Aviation University of China},
             city={Tianjin},
             postcode={300300},
             country={China}}

\begin{abstract}
In this paper, we propose a fast balanced augmented Lagrangian method (Fast-BALM) for solving a linearly constrained convex optimization problem. This method combines Nesterov acceleration technique and the balanced augmented Lagrangian method proposed by He and Yuan. \textcolor{black}{Under some conditions, we establish convergence rates of $o(k^{s-2})$ measured by the function value residual and $o(k^{-1/2})$ by the feasibility violation, where $k$ is the iteration number and $s\in(3/2,2)$ is a fixed constant.} Finally, numerical experiments on the quadratic programming and the \(\ell_1\)-\(\ell_2\) minimization problem are presented to demonstrate the performance of Fast-BALM.
\end{abstract}




\end{frontmatter}



\section{Introduction}
\label{sec1}

In this paper, we consider the following linearly constrained convex optimization problem:
\begin{equation}\label{1.1}
    \min_{x \in \mathbb{R}^n} \ f(x), \quad \text{s.t.} \ Ax = b,
\end{equation}
where $f: \mathbb{R}^n \to \mathbb{R} \cup \{+\infty\}$ is a proper, convex, lower semi-continuous (but not necessarily differentiable) function, $A \in \mathbb{R}^{m \times n}$ and $b \in \mathbb{R}^m$. \textcolor{black}{Problem \eqref{1.1} serves as a fundamental framework for numerous important applications in diverse fields, including compressive sensing \cite{3}, image processing \cite{1}, distributed optimization \cite{2,5,6,7}, and machine learning \cite{2,4}; see also the references therein.}

The Lagrangian function associated with problem \eqref{1.1} is 
\begin{equation}\label{1.2}
    \mathcal{L}(x, \lambda) = f(x) + \langle \lambda, Ax - b \rangle,
\end{equation}
where $\lambda \in \mathbb{R}^m$ is the Lagrange multiplier. A point $(x^*, \lambda^*) \in \mathbb{R}^n \times \mathbb{R}^m$ is called a saddle point of the Lagrangian function if it satisfies the following inequality:
\[
    \mathcal{L}(x^*, \lambda) \leq \mathcal{L}(x^*, \lambda^*) \leq \mathcal{L}(x, \lambda^*), \quad \forall (x, \lambda) \in \mathbb{R}^n \times \mathbb{R}^m ,
\]
which means that the following KKT conditions hold:
\[
    \begin{cases}
        -A^T \lambda^* \in \partial f(x^*), \\
        Ax^* = b.
    \end{cases}
\]
Here \(x\) and \(\lambda\) are called the primal and dual variables, respectively.
Let $\Omega$ represent the set of  $(x^*, \lambda^*)$ satisfying the KKT conditions, and we assume $\Omega\neq\emptyset$. 

\subsection{Related algorithms}
In recent years, various algorithms have been proposed to solve the linearly constrained convex optimization problem \eqref{1.1}. Among them, the classical augmented Lagrangian method (ALM) \cite{8,9} is fundamental and efficient, and plays an important role in solving convex optimization problems. The specific iteration scheme is as follows:
\[
    \begin{cases}
        x_{k+1} = \arg\min\limits_x \left\{ f(x) + \langle \lambda_k, Ax-b \rangle + \frac{\sigma}{2}\|Ax-b\|^2 \right\}, \\
        \lambda_{k+1} = \lambda_k + \sigma(Ax_{k+1}-b) ,
    \end{cases}
\]
where $\sigma > 0$ is a penalty parameter.
  The update for $x_{k+1}$ generally does not have a closed-form solution and requires an inner loop iteration. To implement the ALM, the proximal version of ALM \cite{10} has been investigated and attracted a wide of attention, which includes the linearized ALM \cite{11,12} as a special case. However, the step-size parameters are governed by \(\|A^T A\|\) to ensure the convergence of these algorithms. In order to remove the restriction on the step-size parameters, He and Yuan \cite{13} introduced the balanced augmented Lagrangian method (Balanced ALM):
\begin{equation}
\label{4}
    \begin{cases}
        x_{k+1} = \arg\min\limits_x \left\{ f(x) + \frac{r}{2} \left\| x - \left( x_k - \frac{1}{r}A^T\lambda_k \right) \right\|^2 \right\}, \\
        \lambda_{k+1} = \lambda_k + H_0^{-1}(A(2x_{k+1}-x_k)-b),
    \end{cases}
\end{equation}
where $H_0 = \frac{1}{r}AA^T + \delta I$ is a symmetric positive definite matrix with parameters $r > 0$ and $\delta > 0$. 
This method achieves a balanced computational load by updating $\lambda_{k+1}$ via solving the following linear equations:
\[
\left( \frac{1}{r} AA^T + \delta I \right) (\lambda - \lambda_k) - \bigl[ A(2x_{k+1} - x_k) - b \bigr] = 0.
\]
Following this idea, Xu \cite{14} developed a dual-primal balanced ALM that adopts a reversed dual-primal update order to generate the new iterate. This variant retains the per-iteration computational complexity of the original Balanced ALM. The iterative process is formulated as:
\begin{equation}\label{a}
    \begin{cases}
        x_{k+1} = \arg\min\limits_x \left\{ f(x) + \frac{r}{2} \left\| x - \left( x_k - \frac{1}{r}A^T(2\lambda_k-\lambda_{k-1}) \right) \right\|^2 \right\}, \\
        \lambda_{k+1} = \lambda_k + H_0^{-1}(Ax_{k+1}-b).
    \end{cases}
\end{equation}

Both the classical ALM and the standard (dual-primal) balanced ALM achieve an $\mathcal{O}(\frac{1}{k})$ convergence rate. Recently, under the assumption that the objective function $f$ is strongly convex, Zhang et al \cite{25} developed accelerated (dual-primal) balanced ALM that establish an $\mathcal{O}(\frac{1}{k^2})$ convergence rate. The iteration scheme is given as follows:
\begin{equation}
\label{6}
    \begin{cases}
        x_{k+1} = \arg\min\limits_x \left\{ f(x) + \frac{r_k}{2} \left\| x - \left( x_k - \frac{1}{r_k} A^T \lambda_k \right) \right\|^2 \right\}, \\[8pt]
        \widetilde{x}_{k+1} = x_{k+1} +\displaystyle\frac{r_k}{r_{k+1}} (x_{k+1} - x_k), \\
        \lambda_{k+1} = \lambda_k + {r_{k+1}}\left(AA^T + \delta I \right)^{-1} \left( A \widetilde{x}_{k+1} - b \right),
    \end{cases}
\end{equation}
where $r_{k+1}$ satisfies $r_{k+1}^2 \leq (r_k + \mu)r_k$, and $\mu\geq0$ is a strongly convex coefficient.

Dynamical systems are widely employed as an efficient tool for solving linearly constrained convex optimization problems, especially continuous-time primal-dual dynamics. Early studies on dynamical systems for constrained optimization have primarily focused on first-order formulations \cite{Luo2022PrimalDualFlow}. However, the rate of convergence analysis for first-order primal-dual dynamics often relies on supplementary conditions \cite{DingJovanovic2019,TangQuLi2020,WangEtAl2021,LiangWangYin2019}.

\textcolor{black}{For smooth convex optimization problems with linear equality constraints, 
Zeng et al.~\cite{ZengLeiChen2023} proposed a continuous-time primal-dual dynamical system based on Nesterov's acceleration scheme 
(taking the case with an extrapolation coefficient of $1/2$ as an example):
\begin{equation}\label{eq:zeng_pd_dyn}
	\begin{cases}
		\ddot{x}(t)+\dfrac{\alpha}{t}\dot{x}(t)
		=-\nabla f(x(t))
		-A^T\!\left(\lambda(t)+\dfrac{t}{2}\dot{\lambda}(t)\right)
		-A^T(Ax(t)-b),\\[6pt]
		\ddot{\lambda}(t)+\dfrac{\alpha}{t}\dot{\lambda}(t)
		=A\!\left(x(t)+\dfrac{t}{2}\dot{x}(t)\right)-b.
	\end{cases}
\end{equation}
Here, $\alpha/t$ is an asymptotically vanishing damping coefficient. When $\alpha>3$, they established an $\mathcal{O}(1/t^2)$ convergence rate for the primal-dual gap and an $\mathcal{O}(1/t)$ convergence rate for the feasibility violation $\|Ax(t)-b\|$.
Boţ and Nguyen~\cite{BotNguyen2021} improved the latter bound to $\mathcal{O}(1/t^2)$ and, under appropriate conditions, proved that the primal-dual trajectory asymptotically converges weakly to a primal-dual optimal solution. 
Hulett and Nguyen~\cite{HulettNguyen2023} further introduced time rescaling into this class of systems, making the convergence rates dependent on the time-rescaling function and yielding faster convergence rates under suitable conditions. 
He et al.~\cite{HeHuFang2021Inertial} and Attouch et al.~\cite{AttouchEtAl2022} extended the study of such second-order primal-dual dynamical systems to separable convex optimization problems with linear equality constraints. 
For smooth convex optimization problems subject to both affine and closed convex set constraints, Zhao et al.~\cite{ZhaoEtAl2023Mirror} proposed accelerated primal-dual mirror dynamics, with the set constraint incorporated through a mirror map, and established an $\mathcal{O}(1/t^2)$ convergence rate for the primal-dual gap under appropriate conditions.}

\textcolor{black}{Since both the primal and dual dynamics in the above systems are governed by second-order ordinary differential equations, these systems involve inertial terms in both variables and are generally more involved to solve numerically. This naturally raises the question of whether comparable fast convergence rates can be retained by introducing inertia only into the primal dynamics, thereby simplifying the dual dynamics and reducing the associated computational burden. In 2022, He et al. investigated two types of ``second-order primal'' $+$ ``first-order dual'' dynamical systems for convex optimization problems with linear equality constraints: one with constant viscous damping and time scaling~\cite{HeHuFang2022TimeScaling}, and the other with the vanishing damping coefficient $\alpha/t$ and time scaling \( \beta(t)\)~\cite{22}. The latter system is given by}
\[
\begin{cases} 
\ddot{x}(t) + \frac{\alpha}{t} \dot{x}(t) = -\beta(t)\bigl(\nabla f(x(t)) + A^T \lambda(t)\bigr) + \epsilon(t), \\ 
\dot{\lambda}(t) = t \beta(t)\left(A(x(t) + \frac{t}{\alpha-1} \dot{x}(t)) - b\right),
\end{cases}
\]
where \( t > 0 \), \( \alpha > 1 \) and \( \epsilon(t)\) is a perturbation coefficient. By introducing the auxiliary variable $y(t) = x(t) + \frac{t}{\alpha - 1} \dot{x}(t)$, the above system is rewritten as:
\begin{equation}\label{dlxt}
\begin{cases} 
y(t) = x(t) + \frac{t}{\alpha - 1} \dot{x}(t), \\
\frac{\alpha - 1}{t} \dot{y}(t) = -\beta(t)\bigl(\nabla f(x(t)) + A^T \lambda(t)) + \epsilon(t), \\
\dot{\lambda}(t) = t \beta(t)\bigl(Ay(t) - b).
\end{cases}
\end{equation}
Through time discretization of (\ref{dlxt}), the fast primal-dual (FPD) algorithm is proposed in \cite{22}, the iteration scheme of which is given as follows:
\begin{equation}
\label{44}
\begin{cases}
\bar{x}_k = x_k + \frac{k-\theta}{k+\alpha-\theta}(x_k - x_{k-1}), \quad {\color{black}\zeta_k} = \frac{k+1-\theta}{k+\alpha-\theta}Ax_k + \frac{\alpha-1}{k+\alpha-\theta}b, \\[1.5ex]
x_{k+1} = \arg\min\limits_x \{ f(x) + \frac{k+\alpha-\theta}{2k\beta_k} \|x - \bar{x}_k\|^2 + \frac{k(k+\alpha-\theta)\beta_k}{2(\alpha-1)} \|Ax - {\color{black}\zeta_k}\|^2 \\
\qquad\qquad + \langle A^T\lambda_k - \frac{\epsilon_k}{\beta_k}, x \rangle \}, \\[1.5ex]
y_{k+1} = x_{k+1} + \frac{k+1-\theta}{\alpha-1}(x_{k+1} - x_k), \\[1ex]
\lambda_{k+1} = \lambda_k + k\beta_k(Ay_{k+1} - b).
\end{cases}
\end{equation}
\textcolor{black}{In 2024, to solve convex optimization problems subject to both linear and set constraints, Zhao et al.~\cite{ZhaoEtAl2024Projection} proposed two accelerated primal-dual projection neurodynamic approaches with time scaling and established an $\mathcal{O}\bigl(1/(t^2\beta(t))\bigr)$ convergence rate under appropriate conditions.}

\subsection{Motivations and contributions}
\textcolor{black}{
We observe that, in the FPD algorithm, the update of the primal variable requires solving a subproblem whose objective function contains a quadratic penalty term for the constraints. Therefore, at each step of the outer iteration, the update of the primal variable is completed through a certain number of inner iterations, which may lead to considerable time overhead  in practice. A similar augmented constraint feedback term also appears in the dynamical systems proposed by Zhao et al.~\cite{ZhaoEtAl2024Projection}.}

Motivated by the above studies, we integrate the balanced framework with the FPD algorithm, and propose the fast balanced augmented Lagrangian method (Fast-BALM). Drawing upon the “balance” idea, we decouple the objective function \(f(x)\) and the coefficient matrix \(A\) in the primal subproblem of the FPD algorithm and shift the handling of matrix \(A\) to the update of the dual variable, thereby balancing the computational cost of the primal and dual variable updates. Specifically, for the primal subproblem, after ignoring the quadratic penalty term, it can be rewritten as:
\begin{equation}\label{1.8}
x_{k+1} = \arg\min\limits_x \left\{ f(x) + \frac{k+\alpha-\theta}{2k\beta_k} \left\| x - \bar{x}_k + \frac{k\beta_k}{k+\alpha-\theta} \left( A^T\lambda_k - \frac{\epsilon_k}{\beta_k} \right) \right\|^2 \right\},
\end{equation}
then the solution of \eqref{1.8} can also be given by the closed-form representation of \( \text{prox}_{r_k f} \), as follows:
\[
x_{k+1} = \operatorname{prox}_{r_k f} \left( \bar{x}_k - r_k \left( A^T \lambda_k - \frac{\epsilon_k}{\beta_k} \right) \right),
\]
where $r_k = \frac{k \beta_k}{k + \alpha - \theta}$. Instead of updating the dual variables, we solve the following linear equations:
\[
\left(AA^T + \delta I \right)(\lambda - \lambda_k) = \eta_{k+1} (A y_{k+1} - b).
\]
where $\eta_k$ is the dual step-size.

In this paper, we propose the Fast-BALM algorithm, which avoids the substantial computational overhead caused by the difficulty of solving the primal subproblem. \textcolor{black}{Subsequently, we rigorously analyze the sequences generated by the Fast-BALM algorithm and establish that the function value residual satisfies \(|f(x_k)-f(x^*)|=o(k^{s-2})\) and the feasibility violation satisfies \(\|Ax_k-b\|=o(k^{-1/2})\) under general convexity assumptions.} Finally, we present numerical experiments to illustrate the practical performance of the proposed algorithm, which outperforms several existing methods in terms of iteration complexity and running time via restart strategy.

\subsection{Organization}
The remainder of this paper is organized as follows. Section \ref{sec2} introduces the preliminary mathematical concepts and the related lemmas essential for our analysis. Section \ref{sec3} details the formulation of the proposed Fast-BALM algorithm and provides a rigorous proof of its convergence properties. Section \ref{sec4} presents the numerical experiments to empirically validate the superiority of our method. Finally, Section \ref{sec5} draws the conclusions.

\section{Preliminaries}
\label{sec2}
Let $\mathbb{R}^n$ denote an $n$-dimensional Euclidean space endowed with the inner product $\langle\cdot,\cdot\rangle$ and its induced norm $\|\cdot\|$. Given a real, symmetric, and positive definite matrix $M$ of order $n$, we define the $M$-weighted inner product as $\langle x, y \rangle_M := \langle x, My \rangle$ and its induced norm as $\|x\|_M := \sqrt{\langle x, x \rangle_M}$ for any  $x,y\in \mathbb{R}^n$.  


Let $\varphi$ be a proper, convex and lower semi-continuous function, the subdifferential of $\varphi$ at $x \in dom(\varphi)$, defined as
\begin{equation}\label{2.2}
    \partial \varphi(x) = \{ v \in \mathbb{R}^n \mid \varphi(y) \geq \varphi(x) + \langle v, y - x \rangle, \quad \forall y \in \mathbb{R}^n\}.
\end{equation}
The proximal operator of $\varphi$ at $x \in \mathbb{R}^n$ with $\tau > 0$ is uniquely defined as
\[
    \mathrm{prox}_{\tau \varphi}(x) = {\arg\min\limits_{y\in \mathbb{R}^n}} \left\{ \varphi(y) + \frac{1}{2\tau}\|y - x\|^2 \right\}.
\]
For $x, p \in \mathbb{R}^n$, we have from (\cite{26}, Sect.~24.1) that
\begin{equation}\label{2.3}
    p = \mathrm{prox}_{\tau \varphi}(x) \quad \text{if and only if} \quad \frac{1}{\tau}(x - p) \in \partial \varphi(p).
\end{equation}

\begin{lemma}
\label{lem1}
 (\cite{27}, Lemma~2.2) For any $u, v, w \in \mathbb{R}^n$ and any real, symmetric, and positive definite matrix $M$ of order $n$, the following identities hold:
\begin{equation}\label{2.4}
    \langle u, v \rangle =\frac{1}{2}\left( \|u + v\|^2 - \|u\|^2 - \|v\|^2\right),
\end{equation}
\begin{equation}\label{2.5}
    \langle u - v, u - w \rangle_M = \frac{1}{2}\left( \| u - v \|_M^2 + \| u - w \|_M^2 - \| v - w \|_M^2 \right).
\end{equation}
\end{lemma}

\begin{lemma}
\label{lem2} (\cite{28}, Lemma~5.14) Let $\{a_k\}$ and $\{b_k\}$ be two nonnegative sequences.
Assume $\sum_{k=1}^{+\infty} b_k < +\infty$ and
\[
a_k^2 \leq c^2 + \sum_{j=1}^{k} b_j a_j, \quad \forall k \in \mathbb{N},
\]
where $c$ is a nonnegative constant. Then,
\[
\sup_{k \geq 1} a_k \leq c + \sum_{j=1}^{+\infty} b_j < +\infty.
\]
\end{lemma}

\begin{lemma}
\label{lem3} (\cite{22}, Lemma~4) Let $\{g_k\}$ be a sequence of vectors in $\mathbb{R}^n$ and $\{a_k\}$ be a sequence in $\mathbb{R}$. Assume there exists $k_0 \geq 1$ such that for any $k\geq k_0$, $a_k \in [0,1)$ and
\[
\left\| g_{k+1} + \sum_{j=k_0}^{k} a_j g_j \right\| \leq C, 
\]
where $C$ is a positive constant.
Then,
\[
\sup_{k \geq k_0} \|g_k\| < +\infty.
\]
\end{lemma}

\section{Main results}
\label{sec3}
In this section, we propose a fast balanced augmented Lagrangian method for solving the problem \eqref{1.1}, and present the convergence properties of the algorithm under some suitable conditions.

Let \( \delta > 0 \) denote an arbitrary positive constant. We introduce a positive definite matrix \( H \in \mathbb{R}^{m \times m} \) defined as
\[
H = A A^T + \delta I .
\]
Then, we show the scheme of our algorithm.

\begin{algorithm}[H]
\caption{Fast balanced augmented Lagrangian method (Fast-BALM)}
\label{fast_balm}
\begin{algorithmic}
\State \textbf{Initialization}: Choose $\alpha \geq 2$, $\theta \geq 0$, $x_0  \in \mathbb{R}^n$, $\lambda_0 \in \mathbb{R}^m$, $\{ \epsilon_k \} \subset \mathbb{R}^n$, $ \eta_k > 0$. Set $x_1 = x_0 $, $\lambda_1=\lambda_0$.
\For{$k = 1,2,\cdots$}
\State \textbf{Step 1}: Compute 
\begin{equation}\label{3.2}
\bar{x}_k = x_k + \frac{k - \theta}{k + \alpha - \theta}(x_k - x_{k-1}).
\end{equation}
\State \textbf{Step 2}: Choose $\beta_k > 0$. Set
\[
r_k = \frac{k \beta_k}{k + \alpha - \theta}
.\]
\State Update the primal variable
\begin{equation}\label{3.3}
x_{k+1} = \operatorname{prox}_{r_k f} \left( \bar{x}_k - r_k \left( A^T \lambda_k - \frac{\epsilon_k}{\beta_k} \right) \right).
\end{equation}
\State \textbf{Step 3}: Compute 
\begin{equation}\label{3.4}
y_{k+1} = x_{k+1} + \frac{k + 1 - \theta}{\alpha - 1}(x_{k+1} - x_k).
\end{equation}
\State Update the dual variable
\begin{equation}\label{3.5}
\lambda_{k+1} = \lambda_k + \eta_{k+1} H^{-1}(A y_{k+1} - b).
\end{equation}
\If{A stopping condition is satisfied}
\State \textbf{Return} $(x_{k+1}, \lambda_{k+1})$
\EndIf
\EndFor
\end{algorithmic}
\end{algorithm}

\textcolor{black}{
\begin{remark}
\label{rem0} 
Algorithm~\ref{fast_balm} can be viewed as a semi-implicit discretization of the dynamical system~(\ref{dlxt}), with \(t\beta_t\) replaced by \(\eta(t) H^{-1}\), leading to the following scheme:
\begin{equation}
\left\{
\begin{aligned}
& y_k = x_k + \frac{k-\theta}{\alpha-1}(x_k - x_{k-1}), \\
& \frac{\alpha-1}{k}\big(y_{k+1} - y_k\big)
\in -\beta_k\big(\partial f(x_{k+1}) + A^\mathrm{T}\lambda_{k}\big) + \epsilon_k, \\
& \lambda_{k+1} - \lambda_k = \eta_{k+1}H^{-1}\big(A y_{k+1} - b\big),
\end{aligned}
\right.
\label{sjls}
\end{equation}
where \(H\) defines a fixed metric on the dual space. The equivalence between Algorithm~\ref{fast_balm} and the time-discretization scheme~\eqref{sjls} is straightforward, and its proof is essentially the same as that of Proposition~1 in~\cite{22}.
\end{remark}
}

\begin{remark}
\label{rem1} 
In Algorithm \ref{fast_balm}, \eqref{3.5} can be reduced to finding \(\lambda_{k+1}\) such that
\begin{equation}\label{3.6}
H(\lambda - \lambda_k) = \eta_{k+1} (A y_{k+1} - b).
\end{equation}
Efficiently solving this matrix inversion problem \eqref{3.6} is crucial for our algorithm. Note that the matrix \(H\) is positive definite, so it is easy to decompose. In practice, we can perform one and only one Cholesky decomposition, and convert the matrix inversion problem into solving two triangular linear systems (one upper triangular and one lower triangular) in each iteration \cite{29}.
\end{remark}

\begin{remark}
\label{rem2} 
Based on the framework of the Balanced ALM \eqref{4}, Algorithm \ref{fast_balm} can also be regarded as having made modifications in the following two aspects: it applies an inertial extrapolation to the primal variable to harness historical information and it replaces the conventional extrapolation term $(2x_{k+1}-x_k)$ in the dual update with a more flexible formulation $(x_{k+1} + \frac{k + 1 - \theta}{\alpha - 1}(x_{k+1} - x_k))$.

\textcolor{black}{
  Note that the acceleration mechanism in Algorithm \ref{fast_balm} differs from that of the accelerated (dual-primal) balanced ALM of Zhang et al.~\cite{25} (ABALM): first, the iterative scheme (\ref{6}) shows that ABALM accelerates only the dual variable, whereas Algorithm \ref{fast_balm} accelerates both the primal and dual variables; second, the extrapolation coefficient for the dual variable is different; and finally, ABALM’s convergence rate relies on strong convexity, while ours holds under the weaker assumption that $f$ is proper, convex, and lower semicontinuous (not necessarily differentiable).
}
\end{remark}

\textcolor{black}{
We first establish a one-step descent inequality, which forms the basis for the subsequent convergence analysis of Algorithm \ref{fast_balm}.
}
\begin{lemma}
\label{lem4}
Suppose that $\{(x_k, y_k, \lambda_k)\}$ is the sequence generated by Algorithm \ref{fast_balm}, $(x^*, \lambda^*) \in \Omega$, and $\{\beta_k\}$ satisfies
\begin{equation}\label{3.7}
0 < \beta_k \leq \min \left\{
\begin{aligned}
    & \frac{(k + \alpha - \theta-1)(k-1)\beta_{k-1}}{k(k+1-\theta)}, \\[1ex]
    & \left(\frac{\alpha-1}{\eta_{k-1}} - (k-1)\beta_{k-1}\right) \frac{\eta_k (k-1)\beta_{k-1}}{k(\alpha-1)}
\end{aligned}
\right\}.
\end{equation}
Then, for any $k \geq \max\{1, \theta - 1\}$, we have
\[
\begin{aligned}
\mathcal{E}_{k+1}&\leq\mathcal{E}_k  -\frac{k \beta_{k}(\alpha-1)}{2 \eta_{k}} \|\lambda_{k} - \lambda_{k-1}\|_{H}^{2} + (\alpha - 1)\langle k\epsilon_k,y_{k+1}-x^*\rangle,
\end{aligned}
\]
where
\begin{equation}\label{3.9}
\begin{aligned}
\mathcal{E}_k &= k(k + 1 - \theta)\beta_k \bigl( \mathcal{L}(x_k, \lambda^*) - \mathcal{L}(x^*, \lambda^*) \bigr) \\
&\quad + \frac{1}{2} \bigl\| (\alpha - 1)(y_k - x^*) \bigr\|^2 + \frac{k \beta_k (\alpha - 1)}{2 \eta_k} \| \lambda_{k-1} - \lambda^* \|_H^2. 
\end{aligned}
\end{equation}
\end{lemma}

\begin{proof}
 By using  \eqref{2.3}, \eqref{3.3} and $r_k = \frac{k \beta_k}{k + \alpha - \theta}$ , we get
\begin{align}\label{3.10}
\frac{k+\alpha-\theta}{k\beta_{k}}(\overline{x}_{k}-x_{k+1})-(A^T\lambda_{
k} - \frac{\epsilon_k}{\beta_{k}})&\in \partial f(x_{k+1}).
\end{align}
From \eqref{3.2} and \eqref{3.4} , we have
\[
(k+\alpha-\theta)( x_{k+1} - \overline{x}_{k}) = (\alpha-1)(y_{k+1} - y_k).
\]
Then \eqref{3.10} can be rewritten as
\[
-\frac{\alpha-1}{k\beta_{k}}(y_{k+1} - y_k) - A^T\lambda_{k} + \frac{\epsilon_k}{\beta_{k}} \in \partial f(x_{k+1}). 
\]

Denote
\begin{align}\label{3.13}
\xi_{k} := -\frac{\alpha-1}{k\beta_{k}}(y_{k+1} - y_k) - A^T\lambda_{k} + \frac{\epsilon_k}{\beta_{k}}. 
\end{align}
This, together with the convexity of $f$ and \eqref{2.2}, implies that
\[
f(x_{k+1}) - f(x^{*}) \leq -\langle \xi_{k}, x^{*} - x_{k+1} \rangle .
\]
Combining with the definition of $\mathcal{L}(x, \lambda)$ in \eqref{1.2}, it follows that 
\begin{equation}\label{3.15}
\begin{split}
\mathcal{L}(x_{k+1}, \lambda^*) - \mathcal{L}(x^*, \lambda^*) &= f(x_{k+1}) - f(x^*) + \langle \lambda^*, A x_{k+1} - b \rangle \\
&\leq \langle -\xi_k, x^* - x_{k+1} \rangle + \langle \lambda^*, A x_{k+1} - b \rangle.
\end{split}
\end{equation}
Similarly, we can infer that
\begin{equation}\label{3.16}
\begin{split}
\mathcal{L}(x_{k+1}, \lambda^*) - \mathcal{L}(x_k, \lambda^*) &= f(x_{k+1}) - f(x_k) + \langle \lambda^*, A x_{k+1} - A x_k \rangle \\
&\leq \langle -\xi_k, x_k - x_{k+1} \rangle + \langle \lambda^*, A x_{k+1} - A x_k \rangle.
\end{split}
\end{equation}
Since $k + 1 - \theta \geq 0$ and $\alpha \geq 2$, from the equality \eqref{3.15} and \eqref{3.16}, we obtain
\begin{align}\label{3.17}
& (\alpha - 1)\left( \mathcal{L}(x_{k+1}, \lambda^*) - \mathcal{L}(x^*, \lambda^*) \right) + (k + 1 - \theta)\left( \mathcal{L}(x_{k+1}, \lambda^*) - \mathcal{L}(x_k, \lambda^*) \right) \notag \\
&\leq \left\langle -\xi_k, (\alpha - 1)(x^* - x_{k+1}) \right\rangle + \left\langle \lambda^*, (\alpha - 1)(A x_{k+1} - b) \right\rangle \notag \\
&\quad + \left\langle -\xi_k, (k + 1 - \theta)(x_k - x_{k+1}) \right\rangle + \left\langle \lambda^*, (k + 1 - \theta)(A x_{k+1} - A x_k) \right\rangle \notag \\
&= \left\langle -\xi_k, (\alpha - 1)\left( x^* - x_{k+1} + \frac{k + 1 - \theta}{\alpha - 1}(x_k - x_{k+1}) \right) \right\rangle \notag \\
&\quad +\left\langle \lambda^*, (\alpha - 1)\left[ A \left( x_{k+1} + \frac{k + 1 - \theta}{\alpha - 1}(x_{k+1} - x_k) \right) - b \right] \right\rangle \notag \\
&= \left\langle -\xi_k, (\alpha - 1)(x^* - y_{k+1}) \right\rangle + \left\langle \lambda^*, (\alpha - 1)(A y_{k+1} - b) \right\rangle \quad \notag \\
&= (\alpha - 1)\left[ \left\langle -\xi_k, x^* - y_{k+1} \right\rangle + \left\langle A^T \lambda^*, y_{k+1} - x^* \right\rangle \right] \notag \\
&= (\alpha - 1)\left\langle -\xi_k - A^T \lambda^*, x^* - y_{k+1} \right\rangle,
\end{align}
where the second equality follows from the definition of $y_{k+1}$ in \eqref{3.4}, and the third equality uses $Ax^* = b$.    
By multiplying both sides of \eqref{3.17} by $k\beta_k$ and recalling the definition of $\xi_k$ given in \eqref{3.13}, it follows that
\begin{align}\label{3.18}
& k\beta_k(\alpha - 1)\big( \mathcal{L}(x_{k+1}, \lambda^*) - \mathcal{L}(x^*, \lambda^*) \big) \notag \\
& \qquad+ k\beta_k(k + 1 - \theta)\big( \mathcal{L}(x_{k+1}, \lambda^*)  - \mathcal{L}(x_k, \lambda^*) \big) \notag \\
\leq & \; k\beta_k (\alpha - 1) \langle -\xi_{k} - A^T \lambda^*, x^* - y_{k+1} \rangle \notag \\
= & \; k\beta_k (\alpha - 1) \left\langle \frac{\alpha - 1}{k\beta_k} (y_{k+1} - y_k) + A^T \lambda_k - A^T \lambda^* - \frac{\epsilon_k}{\beta_k}, x^* - y_{k+1} \right\rangle \notag \\
= & \; (\alpha - 1)^2 \langle y_{k+1} - y_k, x^* - y_{k+1} \rangle + k\beta_k (\alpha - 1) \langle A^T (\lambda_k - \lambda^*), x^* - y_{k+1} \rangle \notag \\
& \quad - (\alpha - 1) \langle k \epsilon_k, x^* - y_{k+1} \rangle .
\end{align}
Next, we treat the two inner product terms on the right-hand side of \eqref{3.18}. First, utilizing the formula \eqref{2.4}, we have
\begin{equation}\label{3.19}
\begin{aligned}
&(\alpha - 1)^2 \langle y_{k+1} - y_k, x^* - y_{k+1} \rangle \\
=&\ \frac{(\alpha - 1)^2}{2} \| y_k - x^* \|^2 - \frac{(\alpha - 1)^2}{2} \| y_{k+1} - y_k \|^2 - \frac{(\alpha - 1)^2}{2} \| y_{k+1} - x^* \|^2.
\end{aligned}
\end{equation}
Second, since \eqref{3.5} yield $b = A y_k - \frac{1}{\eta_k} H (\lambda_k - \lambda_{k-1})$, from $Ax^*=b$ and \eqref{2.5}, we obtain
\begin{equation}\label{3.20}
\begin{aligned}
&k\beta_k (\alpha - 1) \langle A^T (\lambda_k - \lambda^*), x^* - y_{k+1} \rangle \\
=&\ k \beta_k (\alpha - 1) \langle \lambda_k - \lambda^*, b - A y_{k+1} \rangle \\
=&\ k \beta_k (\alpha - 1) \left\langle \lambda_k - \lambda^*, A y_k - \frac{1}{\eta_k} H (\lambda_k - \lambda_{k-1}) - A y_{k+1} \right\rangle \\
=&\ k \beta_k (\alpha - 1) \langle \lambda_k - \lambda^*, A y_k - A y_{k+1} \rangle - \frac{k \beta_k (\alpha - 1)}{\eta_k} \langle \lambda_k - \lambda^*, H (\lambda_k - \lambda_{k-1}) \rangle \\
\leq&\ \frac{(\alpha - 1)^2}{2} \| y_{k+1} - y_k \|^2 + \frac{k^2 \beta_k^2}{2} \| \lambda_k - \lambda^* \|_{AA^T}^2 - \frac{k \beta_k (\alpha - 1)}{2 \eta_k} \| \lambda_k - \lambda^* \|_H^2 \\
 &\ - \frac{k \beta_k (\alpha - 1)}{2 \eta_k} \| \lambda_k - \lambda_{k-1} \|_H^2 + \frac{k \beta_k (\alpha - 1)}{2 \eta_k} \| \lambda_{k-1} - \lambda^* \|_H^2,
\end{aligned}
\end{equation}
Note that
\begin{equation}\label{3.21}
\begin{aligned}
& (\alpha - 1)\left( \mathcal{L}(x_{k+1}, \lambda^*) - \mathcal{L}(x^*, \lambda^*) \right) + (k + 1 - \theta)\left( \mathcal{L}(x_{k+1}, \lambda^*) - \mathcal{L}(x_k, \lambda^*) \right) \\
=&\ (k + \alpha - \theta)\left( \mathcal{L}(x_{k+1}, \lambda^*) - \mathcal{L}(x^*, \lambda^*) \right) - (k + 1 - \theta)\left( \mathcal{L}(x_k, \lambda^*) - \mathcal{L}(x^*, \lambda^*) \right).
\end{aligned}
\end{equation}
Combining \eqref{3.21} with \eqref{3.18}, \eqref{3.19}, \eqref{3.20} and $Ax^* = b$, we arrive at
\begin{equation*}
\begin{aligned}
& k\beta_k (k + \alpha - \theta) \left[ \mathcal{L}(x_{k+1}, \lambda^*) - \mathcal{L}(x^*, \lambda^*) \right] \\
&\quad - k\beta_k (k + 1 - \theta) \left[ \mathcal{L}(x_k, \lambda^*) - \mathcal{L}(x^*, \lambda^*) \right] \\
&\leq \frac{(\alpha - 1)^2}{2} \| y_k - x^* \|^2 - \frac{(\alpha - 1)^2}{2} \| y_{k+1} - x^* \|^2 - (\alpha - 1) \langle k \epsilon_k, x^* - y_{k+1} \rangle \\
&\quad + \frac{k^2 \beta_k^2}{2} \| \lambda_k - \lambda^* \|_{AA^T}^2 - \frac{k\beta_k (\alpha - 1)}{2 \eta_k} \| \lambda_k - \lambda^* \|_H^2 \\
&\quad - \frac{k\beta_k (\alpha - 1)}{2 \eta_k} \| \lambda_k - \lambda_{k-1} \|_H^2 + \frac{k\beta_k (\alpha - 1)}{2 \eta_k} \| \lambda_{k-1} - \lambda^* \|_H^2 \\
&\leq \frac{(\alpha - 1)^2}{2} \| y_k - x^* \|^2 - \frac{(\alpha - 1)^2}{2} \| y_{k+1} - x^* \|^2 - (\alpha - 1) \langle k \epsilon_k, x^* - y_{k+1} \rangle \\
&\quad - \left( \frac{k\beta_k (\alpha - 1)}{2 \eta_k} - \frac{k^2 \beta_k^2}{2} \right)\| \lambda_k - \lambda^* \|_H^2 - \frac{k\beta_k (\alpha - 1)}{2 \eta_k} \| \lambda_k - \lambda_{k-1} \|_H^2 \\
&\quad + \frac{k\beta_k (\alpha - 1)}{2 \eta_k} \| \lambda_{k-1} - \lambda^* \|_H^2,
\end{aligned}
\end{equation*}
which implies that
\begin{equation}\label{3.23}
\begin{aligned}
& k\beta_k (k + \alpha - \theta) \left[ \mathcal{L}(x_{k+1}, \lambda^*) - \mathcal{L}(x^*, \lambda^*) \right] + \frac{(\alpha - 1)^2}{2} \| y_{k+1} - x^* \|^2 \\
&\quad - (\alpha - 1) \langle k \epsilon_k, y_{k+1} - x^* \rangle + \left( \frac{k\beta_k (\alpha - 1)}{2 \eta_k} - \frac{k^2 \beta_k^2}{2} \right) \| \lambda_k - \lambda^* \|_H^2 \\
&\leq k\beta_k (k + 1 - \theta) \left[ \mathcal{L}(x_k, \lambda^*) - \mathcal{L}(x^*, \lambda^*) \right] + \frac{(\alpha - 1)^2}{2} \| y_k - x^* \|^2 \\
&\quad + \frac{k\beta_k (\alpha - 1)}{2 \eta_k} \| \lambda_{k-1} - \lambda^* \|_H^2 - \frac{k\beta_k (\alpha - 1)}{2 \eta_k} \| \lambda_k - \lambda_{k-1} \|_H^2.
\end{aligned}
\end{equation}

Since $\mathcal{L}(x_{k+1}, \lambda^*) - \mathcal{L}(x^*, \lambda^*) \geq 0$, from \eqref{3.7} and \eqref{3.9}, we get that
\begin{align*}
\mathcal{E}_{k+1}&\leq\mathcal{E}_k  -\frac{k \beta_{k}(\alpha-1)}{2 \eta_{k}} \|\lambda_{k} - \lambda_{k-1}\|_{H}^{2} + (\alpha - 1)\langle k\epsilon_k,y_{k+1}-x^*\rangle.
\end{align*}
The proof is complete. 
\end{proof}

\textcolor{black}{
\begin{theorem}
\label{th1}
Let $\{(x_k, y_k, \lambda_k)\}$ be the sequence generated by Algorithm \ref{fast_balm} and $(x^*, \lambda^*) \in \Omega$. Suppose that $\{\epsilon_k\}$ satisfies $\sum_{k=1}^{+\infty} k \|\epsilon_k\| < +\infty$, and that $\{\beta_k\}$ and $\{\eta_k\}$ satisfy \eqref{3.7} and $\displaystyle\lim_{k\to+\infty} k^2 \beta_k = +\infty$. Then, the sequences $\{x_k\}$, $\{y_k\}$ are bounded, $\{\mathcal E_k\}$ converges and 
        \begin{equation*}
            \mathcal L(x_k,\lambda^*)-\mathcal L(x^*,\lambda^*)
            =\mathcal{O} \left(\frac{1}{k^2\beta_k}  \right).
            \label{eq:fbalm-new-basic-rates}
        \end{equation*}
\end{theorem}}
\begin{proof}
 By Lemma \ref{lem4} and \eqref{3.9}, there exists $k_1\geq\max\{1,\theta-1\}$ such that
    \begin{align}\label{3.24}
        \frac{1}{2}\| (\alpha - 1)(y_k - x^*) \|^2 &\leq \mathcal{E}_k \notag \\
        &\leq \mathcal{E}_{k_1} + \sum_{j=k_1 + 1}^k \langle (\alpha - 1)(y_j - x^*), (j - 1)\epsilon_{j-1} \rangle \notag \\
        &\leq \mathcal{E}_{k_1} + \sum_{j=k_1}^k (j - 1)\| \epsilon_{j-1} \|\cdot\| (\alpha - 1)(y_j - x^*) \|  ,
    \end{align}
    for any $k \geq k_1$. Note that $\sum\limits_{k=1}^{+\infty} k \| \epsilon_k \| < +\infty$, applying Lemma \ref{lem2}, we get
    \[
    \sup_{k \geq k_1} \| (\alpha - 1)(y_k - x^*) \| < +\infty,
    \]
    thus $\{y_k\}$ is bounded. From~\eqref{3.4}, we have
    \[
    x_k=
    \frac{k-\theta}{k+\alpha-\theta-1}x_{k-1}
    +\frac{\alpha-1}{k+\alpha-\theta-1}y_k.
    \]
    Since \(x_k\) is a convex combination of \(x_{k-1}\) and \(y_k\), the sequence \(\{x_k\}\) is also bounded. Moreover, \eqref{3.24} yields
    \[
    \sup_{k \geq k_1} \mathcal{E}_k \leq \mathcal{E}_{k_1} + \sup_{k \geq k_1} \| (\alpha - 1)(y_k - x^*) \| \cdot \sum_{j=1}^{+\infty} j \| \epsilon_j \| < +\infty,
    \]
    hence $ \{ \mathcal{E}_k \}$ is bounded. From
    \[
    \begin{aligned}
        &\mathcal E_{k} +(\alpha-1)\sum_{j=k}^{+\infty}j\|\epsilon_j\|\|y_{j+1}-x^*\|\\
        &\le \mathcal E_{k-1} +(\alpha-1)(k-1)\|\epsilon_{k-1}\|\|y_{k}-x^*\| +(\alpha-1)\sum_{j=k}^{+\infty}j\|\epsilon_j\|\|y_{j+1}-x^*\|\\
        &=\mathcal E_{k-1} +(\alpha-1)\sum_{j=k-1}^{+\infty}j\|\epsilon_j\|\|y_{j+1}-x^*\|,
    \end{aligned}
    \]
    the sequence
    $\{
    \mathcal E_k+
    (\alpha-1)\sum_{j=k}^{+\infty}
    j\|\epsilon_j\|\|y_{j+1}-x^*\|\}$
    is nonnegative and nonincreasing, hence convergent. It follows that \(\{\mathcal E_k\}\) converges. By~\eqref{3.9}, we have
    \[
    k(k+1-\theta)\beta_k
    \bigl(\mathcal L(x_k,\lambda^*)-\mathcal L(x^*,\lambda^*)\bigr)
    \le \mathcal E_k.
    \]
    Since $\{\mathcal E_k\}$ is bounded,
    we obtain
    \begin{equation*}
        \begin{aligned}
            \mathcal L(x_k,\lambda^*)-\mathcal L(x^*,\lambda^*)
            =\mathcal{O} \left(\frac{1}{k^2\beta_k}  \right).
        \end{aligned}
    \end{equation*}
\end{proof}

\textcolor{black}{
\begin{lemma}\label{lem5}
    Suppose that the conditions of Lemma~\ref{lem4} hold. Then, for any $k \geq \max\{1, \theta - 1\}$, we obtain the following refined inequality:
   \begin{equation}
        \begin{aligned}
            \widetilde{\mathcal E}_{k+1}
            &+\biggl[
            k\left(k+\frac32-\theta\right)\beta_k
            -(k+1)(k+2-\theta)\beta_{k+1}
            \biggr]
            \bigl(\mathcal L(x_{k+1},\lambda^*)-\mathcal L(x^*,\lambda^*)\bigr)
            \\
            &+
            \left(\alpha-\frac32\right)
            \left(k+\frac54-\theta\right)\|x_{k+1}-x_k\|^2
            \\
            &\le
            \widetilde{\mathcal E}_k
            +\left(\alpha-\frac32\right)k\beta_k
            \langle\lambda_k-\lambda^*,Ax_k-b\rangle
            \\
            &+
            k\left\langle
            \epsilon_k,\,
            \frac12(x_{k+1}-x^*)+(k+1-\theta)(x_{k+1}-x_k)
            \right\rangle,
        \end{aligned}
        \label{eq:fbalm-new-auxiliary-descent}
    \end{equation}
where
        \begin{equation}
            \begin{aligned}
                \widetilde{\mathcal E}_k
                :={}&
                k(k+1-\theta)\beta_k
                \bigl(\mathcal L(x_k,\lambda^*)-\mathcal L(x^*,\lambda^*)\bigr)\\
                &\quad+
                \frac12\left\|
                \frac12(x_k-x^*)+(k-\theta)(x_k-x_{k-1})
                \right\|^2
                \\
                &+
                \frac{2\alpha-3}{8}\|x_k-x^*\|^2
                +\frac{(\alpha-1)k\beta_k}{2\eta_k}
                \|\lambda_{k-1}-\lambda^*\|_H^2.
            \end{aligned}
            \label{eq:fbalm-new-auxiliary-energy}
        \end{equation}
\end{lemma}}
\begin{proof}
    From the saddle point property, \(\alpha\ge 2\) and \(k+1-\theta>0\), it follows that \(\widetilde{\mathcal E}_k\ge 0\). Multiplying \eqref{3.15} by \(1/2\) and \eqref{3.16} by \(k+1-\theta\), summing them, scaling by \(k\beta_k\), and substituting the formula of \(\xi_k\) in \eqref{3.13} yields
    \begin{equation}
        \begin{aligned}
            &
            k\left(k+\frac32-\theta\right)\beta_k
            \bigl(\mathcal L(x_{k+1},\lambda^*)-\mathcal L(x^*,\lambda^*)\bigr)
            \\
            &\quad-
            k(k+1-\theta)\beta_k
            \bigl(\mathcal L(x_k,\lambda^*)-\mathcal L(x^*,\lambda^*)\bigr)
            \\
            &\le
            \left\langle
            -(\alpha-1)(y_{k+1}-y_k)
            -k\beta_k A^T(\lambda_k-\lambda^*)+k\epsilon_k,\,
            \right.
            \\
            &\hspace{8mm}\left.
            \frac12(x_{k+1}-x^*)+(k+1-\theta)(x_{k+1}-x_k)
            \right\rangle.
        \end{aligned}
        \label{eq:fbalm-new-auxiliary-convexity}
    \end{equation}
    We next handle the inner product terms in \eqref{eq:fbalm-new-auxiliary-convexity} separately.
    On the one hand, from \eqref{3.4}, it follows that
    \begin{equation}
        \frac12(x_{k+1}-x^*)+(k+1-\theta)(x_{k+1}-x_k)
        =
        (\alpha-1)(y_{k+1}-x^*)
        -\left(\alpha-\frac32\right)(x_{k+1}-x^*).
        \label{eq:fbalm-new-auxiliary-vector}
    \end{equation}
    Subtracting the identity at step $k$ from that at step $k+1$
    in~\eqref{eq:fbalm-new-auxiliary-vector} yields
    \[
    \begin{aligned}
        (\alpha-1)(y_{k+1}-y_{k})&={} \left[\frac12(x_{k+1}-x^*)+(k+1-\theta)(x_{k+1}-x_k)\right]\\
        &-\left[\frac12(x_k-x^*)+(k-\theta)(x_k-x_{k-1})\right] \\
        &+\left(\alpha-\frac32\right)(x_{k+1}-x_k).
    \end{aligned}
    \]
    It follows that
    \begin{equation}
        \label{eq:fbalm-new-primal-inner-product}
        \begin{aligned}
            &-(\alpha-1)\left\langle
            y_{k+1}-y_k,\,
            \frac12(x_{k+1}-x^*)+(k+1-\theta)(x_{k+1}-x_k)
            \right\rangle\\
            &=\frac12
            \left\|\frac12(x_k-x^*)+(k-\theta)(x_k-x_{k-1})\right\|^2\\
            &\quad-\frac12
            \left\|\frac12(x_{k+1}-x^*)+(k+1-\theta)(x_{k+1}-x_k)\right\|^2\\
            &\quad-\frac12
            \left\|
            (\alpha-1)(y_{k+1}-y_k)
            -\left(\alpha-\frac32\right)(x_{k+1}-x_k)
            \right\|^2\\
            &\quad-\frac{2\alpha-3}{8}
            \bigl(\|x_{k+1}-x^*\|^2-\|x_k-x^*\|^2\bigr)\\
            &\quad-\left(\alpha-\frac32\right)
            \left(k+\frac54-\theta\right)\|x_{k+1}-x_k\|^2.
        \end{aligned}
    \end{equation}

    On the other hand, from~\eqref{3.5}, we have
    $Ay_k-b=H(\lambda_k-\lambda_{k-1})/\eta_k$.
    Combining this identity with $Ax^*=b$ and
    \eqref{eq:fbalm-new-auxiliary-vector}, we obtain
    \[
    \begin{aligned}
        &
        A\left[\frac12(x_{k+1}-x^*)+(k+1-\theta)(x_{k+1}-x_k)\right]
        \\
        &=
        (\alpha-1)(Ay_{k+1}-b)
        -\left(\alpha-\frac32\right)(Ax_{k+1}-b)
        \\
        &=
        \frac{\alpha-1}{\eta_k}H(\lambda_k-\lambda_{k-1})
        +
        A\left[(\alpha-1)(y_{k+1}-y_k)
        -\left(\alpha-\frac32\right)(x_{k+1}-x_k)\right]
        \\
        &\quad-\left(\alpha-\frac32\right)(Ax_k-b).
    \end{aligned}
    \]
    This implies
    \begin{equation}
        \label{eq:fbalm-new-dual-inner-product}
        \begin{aligned}
            &-k\beta_k\left\langle
            \lambda_k-\lambda^*,\,
            A\left[\frac12(x_{k+1}-x^*)+(k+1-\theta)(x_{k+1}-x_k)\right]
            \right\rangle\\
            &\le
            \frac{(\alpha-1)k\beta_k}{2\eta_k}
            \bigl(
            \|\lambda_{k-1}-\lambda^*\|_H^2
            -\|\lambda_k-\lambda^*\|_H^2
            -\|\lambda_k-\lambda_{k-1}\|_H^2
            \bigr)\\
            &\quad+\frac{k^2\beta_k^2}{2}\|\lambda_k-\lambda^*\|_H^2+\frac12\left\|
            (\alpha-1)(y_{k+1}-y_k)
            -\left(\alpha-\frac32\right)(x_{k+1}-x_k)
            \right\|^2\\
            &\quad+\left(\alpha-\frac32\right)k\beta_k
            \langle\lambda_k-\lambda^*,Ax_k-b\rangle,
        \end{aligned}
    \end{equation}
    where we have used Young's inequality
    $-\langle u,v\rangle\le(\|u\|^2+\|v\|^2)/2$
    and 
    $\|A^T(\lambda_k-\lambda^*)\|^2
    \le\|\lambda_k-\lambda^*\|_H^2$.
    Substituting~\eqref{eq:fbalm-new-primal-inner-product} and~\eqref{eq:fbalm-new-dual-inner-product} into~\eqref{eq:fbalm-new-auxiliary-convexity}, from~\eqref{eq:fbalm-new-auxiliary-energy} and~\eqref{3.7}, dropping the two nonnegative terms, we can complete the proof.
\end{proof}

\textcolor{black}{Next, we present a specific choice of \(\{\beta_k\}\) and \(\{\eta_k\}\) satisfying the parameter condition~\eqref{3.7} in Lemma~\ref{lem4}, and derive the achievable convergence rates of Algorithm \ref{fast_balm}.}
\textcolor{black}{
\begin{theorem}
    \label{th2}
     Let $\{(x_k,y_k,\lambda_k)\}$ be the sequence generated by Algorithm \ref{fast_balm}
    and $(x^*,\lambda^*)\in\Omega$.
    Assume that $\sum_{k=1}^{+\infty}k\|\epsilon_k\|<+\infty$.
    For a given $s\in(3/2,2)$, set
    \begin{equation}\label{betaeta}
    \beta_k=k^{-s},\quad
    \eta_k=\frac{(\alpha-1)(2s-3)}{2}k^{s-2}.
    \end{equation}
    Then, the following statements hold:
    \renewcommand{\labelenumi}{\textup{(\roman{enumi})}}
    \begin{enumerate}
     \item
        There exists a positive integer \( k_1\ge \max\left\{3,\;2\theta,\; \frac{2(s-1)(\theta-1)}{2s-3}-1 \right\} \) such that
        \[
        \begin{aligned}
            &\sum_{k=k_1}^{+\infty}k^{1-s}\bigl(\mathcal L(x_k,\lambda^*)-\mathcal L(x^*,\lambda^*)\bigr) <+\infty,
				\quad
				\sum_{k=k_1}^{+\infty}k^{2-2s}\|\lambda_k-\lambda^*\|_H^2 <+\infty,\\
				&\sum_{k=k_1}^{+\infty}\|Ax_k-b\|^2<+\infty
				\quad \textit{and} \quad
				\sum_{k=k_1}^{+\infty}k\|x_k-x_{k-1}\|^2<+\infty.
        \end{aligned}
        \]
        \item
        The following holds as $k\to+\infty$:
        \[
	\mathcal L(x_k,\lambda^*)-\mathcal L(x^*,\lambda^*)
	=
	o\!\left(k^{s-2}\right),
	\quad
	\|Ax_k-b\|
	=
	 o\!\left(k^{-\frac12}\right)
	\]
	and
	\[
	|f(x_k)-f(x^*)|
	=
	 o\!\left(k^{s-2}\right).
	\]
    \end{enumerate}
\end{theorem}}
\begin{proof}
Let \( k_1\ge \max\left\{3,\;2\theta,\; \frac{2(s-1)(\theta-1)}{2s-3}-1 \right\} \) be an integer. In the following, we consider \(k\ge k_1\).
    We first verify that the choices of $\{\beta_k\}$ and $\{\eta_k\}$ in~\eqref{betaeta} satisfy~\eqref{3.7}.
    Since $\alpha \geq 2$,
    \[
    \frac{k+\alpha-\theta-1}{k+1-\theta}
    =
    1+\frac{\alpha-2}{k+1-\theta}
    \ge 1,
    \]
    and hence
    \[
    \frac{1}{k^{s-1}}
    \le
    \frac{k+\alpha-\theta-1}{k+1-\theta}
    \frac{1}{(k-1)^{s-1}}
    ,\]
    which implies that
    \[
    \beta_k
    \le
    \frac{(k+\alpha-\theta-1)(k-1)}{k(k+1-\theta)}
    \beta_{k-1}
    .\]
    By \eqref{betaeta},
    \[
    \begin{aligned}
    \frac{(k-1)\beta_{k-1}}{\eta_{k-1}}
    -\frac{k\beta_k}{\eta_k}&=
    \frac{2}{(\alpha-1)(2s-3)}
    \left((k-1)^{3-2s}-k^{3-2s}\right)\\
    &=\frac{2(k-1)^{3-2s}}{(\alpha-1)(2s-3)}\left( 1-(1-\frac{1}{k})^{2s-3} \right).
    \end{aligned}
    \]
    The inequality $(1+h)^t\leq1+th$ holds for all $h>-1$ and $0<t<1$.
    Since $0<2s-3<1$, it follows that
    \begin{align}\label{aotu}
    \left(1-\frac1k\right)^{2s-3}
    \le 1-\frac{2s-3}{k}.
    \end{align}
    Consequently,
    \[
    \begin{aligned}
    &\frac{(k-1)\beta_{k-1}}{\eta_{k-1}}
    -\frac{k\beta_k}{\eta_k}\ge
    \frac{2(k-1)}{k}
    \frac{(k-1)^{2-2s}}{\alpha-1}\ge
    \frac{(k-1)^2\beta_{k-1}^2}{\alpha-1}.
    \end{aligned}
    \]
    Thus, both parameter conditions in \eqref{3.7} hold for all $k\ge k_1$.

Below we prove that \[
\sum_{k=k_1}^{+\infty} k^{1-s}
\bigl(\mathcal L(x_k,\lambda^*)-\mathcal L(x^*,\lambda^*)\bigr)
<+\infty,\quad
\sum_{k=k_1}^{+\infty}k^{2-2s}\|\lambda_k-\lambda^*\|_H^2
<+\infty.\]
Since \(\alpha\ge2\) and \(s>3/2\), we have \(\alpha+s-3>0\). For all $k\ge k_1$,
    \begin{equation}\label{fangsuo1}
        \begin{aligned}
            &
            k(k+\alpha-\theta)\beta_k
            -(k+1)(k+2-\theta)\beta_{k+1}
            \\
            &=
            k^{2-s}+(\alpha-\theta)k^{1-s}
            -(k+1)^{2-s}-(1-\theta)(k+1)^{1-s}
            \\
            &=
            (\alpha+s-3)k^{1-s}+\mathcal O(k^{-s})
            \ge
            \frac{\alpha+s-3}{2}k^{1-s},
        \end{aligned}
    \end{equation}
   where the inequality follows from Taylor expansions of \((1+t)^{2-s}\) and \((1+t)^{1-s}\) at \(t=0\), evaluated at \(t=1/k\).
Similarly, for all $k\ge k_1$, we have
    \begin{equation}\label{fangsuo2}
    \begin{aligned}
        &\frac{(\alpha-1)k\beta_k}{2\eta_k}
        -\frac{k^2\beta_k^2}{2}
        -\frac{(\alpha-1)(k+1)\beta_{k+1}}{2\eta_{k+1}}
        \\
        &\ge
        \frac{k^{3-2s}}{k+1}-\frac12k^{2-2s}
        =\frac{k-1}{2(k+1)}k^{2-2s}
        \ge \frac14 k^{2-2s}.
    \end{aligned}
     \end{equation}
According to the definition of $\{\mathcal{E}_k\}$ in~\eqref{3.9}, \eqref{3.23} can be rewritten as 
    \begin{equation*}
        \begin{aligned}
            &\mathcal E_{k+1}
            +\bigl[k(k+\alpha-\theta)\beta_k
            -(k+1)(k+2-\theta)\beta_{k+1}\bigr]
            \bigl(\mathcal L(x_{k+1},\lambda^*)-\mathcal L(x^*,\lambda^*)\bigr)
            \\
            &+\left[
            \frac{(\alpha-1)k\beta_k}{2\eta_k}
            -\frac{k^2\beta_k^2}{2}
            -\frac{(\alpha-1)(k+1)\beta_{k+1}}{2\eta_{k+1}}
            \right]\|\lambda_k-\lambda^*\|_H^2
            \\
            &\le
            \mathcal E_k+(\alpha-1)\langle k\epsilon_k,y_{k+1}-x^*\rangle.
        \end{aligned}
    \end{equation*}
    Using~\eqref{fangsuo1} and~\eqref{fangsuo2}, it follows that
 \begin{equation}
        \begin{aligned}
            &\mathcal E_{k+1}
            +\frac{\alpha+s-3}{2}k^{1-s}
            \bigl(\mathcal L(x_{k+1},\lambda^*)-\mathcal L(x^*,\lambda^*)\bigr)
            +\frac14 k^{2-2s}\|\lambda_k-\lambda^*\|_H^2
            \\
            &\le
            \mathcal E_k+(\alpha-1)\langle k\epsilon_k,y_{k+1}-x^*\rangle.
        \end{aligned}
        \label{eq234}
    \end{equation}
    Summing~\eqref{eq234} from $k=k_1$ to $k=N$,
    and using \(\mathcal{E}_{N+1}\ge0\) together with the saddle point property, we arrive at
    \[
    \begin{aligned}
        &\frac{\alpha+s-3}{2}
        \sum_{k=k_1}^{N}k^{1-s}
        \bigl(\mathcal L(x_{k+1},\lambda^*)-\mathcal L(x^*,\lambda^*)\bigr)
        +\frac14\sum_{k=k_1}^{N}
        k^{2-2s}\|\lambda_k-\lambda^*\|_H^2
        \\
        &\le
        \mathcal E_{k_1}
        +(\alpha-1)\sum_{k=k_1}^{+\infty}
        k\|\epsilon_k\|\|y_{k+1}-x^*\|
        <+\infty.
    \end{aligned}
    \]
    Combined with \((k+1)^{1-s}\le k^{1-s}\), this further yields
    \[
    \sum_{k=k_1}^{+\infty} k^{1-s}
    \bigl(\mathcal L(x_k,\lambda^*)-\mathcal L(x^*,\lambda^*)\bigr)
    <+\infty,
    \quad
    \sum_{k=k_1}^{+\infty}k^{2-2s}\|\lambda_k-\lambda^*\|_H^2
    <+\infty.
    \]
Using $\|Hv\|^2\le\|H\|_2\|v\|_H^2$, where
    \(\|H\|_2=\lambda_{\max}(H)\), we obtain
\begin{equation}\label{H1H1}
   \sum_{k=k_1}^{+\infty}k^{2-2s}\|H(\lambda_k-\lambda^*)\|^2 \le \|H\|_2\sum_{k=k_1}^{+\infty}k^{2-2s}\|\lambda_k-\lambda^*\|_H^2
    <+\infty.
\end{equation}

   We now prove that $\displaystyle\sum_{k=k_1}^{+\infty}\|Ax_k-b\|^2<+\infty$.
    Define
    \begin{equation}
        g_k:=\frac{(k+\alpha-\theta-1)\eta_k}{\alpha-1}(Ax_k-b).
        \label{eq:fbalm-new-scaled-residual}
    \end{equation}
    By~\eqref{3.4}, \eqref{3.5}, and~\eqref{eq:fbalm-new-scaled-residual},
    \[
    \begin{aligned}
        H(\lambda_k-\lambda_{k-1})
        &=\frac{\eta_k}{\alpha-1}
        \bigl[(k+\alpha-\theta-1)(Ax_k-b)
        -(k-\theta)(Ax_{k-1}-b)\bigr]\\
        &=g_k-\frac{(k-\theta)\eta_k}
        {(k+\alpha-\theta-2)\eta_{k-1}}g_{k-1},
    \end{aligned}
    \]
    rearranging terms and subtracting \(H(\lambda_k-\lambda^*)\), this yields
    \begin{equation}
        \begin{aligned}
            g_k-H(\lambda_k-\lambda^*)
            ={}&
            \frac{(k-\theta)\eta_k}{(k+\alpha-\theta-2)\eta_{k-1}}
            \bigl[g_{k-1}-H(\lambda_{k-1}-\lambda^*)\bigr]
            \\
            &-
            \left[
            1-\frac{(k-\theta)\eta_k}{(k+\alpha-\theta-2)\eta_{k-1}}
            \right]H(\lambda_{k-1}-\lambda^*),
        \end{aligned}
        \label{eq:fbalm-new-residual-recursion}
    \end{equation}
    where
    $\displaystyle\frac{\eta_k}{\eta_{k-1}}=(1-\frac{1}{k})^{2-s}\in(0,1)$, so that $\displaystyle\frac{(k-\theta)\eta_k}{(k+\alpha-\theta-2)\eta_{k-1}} \in (0,1)$. 
    In addition,
    \[
    \begin{aligned}
        1-\frac{(k-\theta)\eta_k}{(k+\alpha-\theta-2)\eta_{k-1}}
        &=
        \frac{\alpha-2}{k+\alpha-\theta-2}
        +\frac{k-\theta}{k+\alpha-\theta-2}
        \left[1-\left(1-\frac1k\right)^{2-s}\right]\\
        &\le \frac{2(\alpha-2)}{k}+\frac1k
        =\frac{2\alpha-3}{k},
    \end{aligned}
    \]
    where the inequality follows from
    $k+\alpha-\theta-2=k-\theta+(\alpha-2)
    \ge k-\theta\ge \displaystyle\frac{k}{2}$
    and $(1-\displaystyle\frac{1}{k})^{2-s}\ge1-\displaystyle\frac{1}{k}$.
    By the convexity of the norm, \eqref{eq:fbalm-new-residual-recursion} yields
    \[
    \begin{aligned}
        \|g_k-H(\lambda_k-\lambda^*)\|^2
        \le{}&
        \|g_{k-1}-H(\lambda_{k-1}-\lambda^*)\|^2+\frac{2\alpha-3}{k}
        \|H(\lambda_{k-1}-\lambda^*)\|^2.
    \end{aligned}
    \]
    Multiplying the above inequality by \(k^{3-2s}\), rewriting the coefficient of the first term on the right-hand side as
\(k^{3-2s}=-\big[(k-1)^{3-2s}-k^{3-2s}\big]+(k-1)^{3-2s}\)
and rearranging terms, this yields
    \[
    \begin{aligned}
        &k^{3-2s}\|g_k-H(\lambda_k-\lambda^*)\|^2
        +
        \bigl[(k-1)^{3-2s}-k^{3-2s}\bigr]
        \|g_{k-1}-H(\lambda_{k-1}-\lambda^*)\|^2\\
        &\le
        (k-1)^{3-2s}\|g_{k-1}-H(\lambda_{k-1}-\lambda^*)\|^2
        +
        (2\alpha-3)k^{2-2s}\|H(\lambda_{k-1}-\lambda^*)\|^2,
    \end{aligned}
    \]
    which, together with
    \[
    \begin{aligned}
        &(k-1)^{3-2s}-k^{3-2s}
        =(k-1)^{3-2s}
        \left[1-\left(1-\frac1k\right)^{2s-3}\right]\ge \frac{2s-3}{k}(k-1)^{3-2s}\\
        &\quad=(2s-3)\frac{k-1}{k}(k-1)^{2-2s}\ge \frac{2s-3}{2}(k-1)^{2-2s},
    \end{aligned}
    \]
    gives
    \begin{equation}
        \label{eq:fbalm-new-weighted-residual}
        \begin{aligned}
            &k^{3-2s}\|g_k-H(\lambda_k-\lambda^*)\|^2
            +\frac{2s-3}{2}(k-1)^{2-2s}
            \|g_{k-1}-H(\lambda_{k-1}-\lambda^*)\|^2\\
            &\le (k-1)^{3-2s}
            \|g_{k-1}-H(\lambda_{k-1}-\lambda^*)\|^2
            +(2\alpha-3)k^{2-2s}
            \|H(\lambda_{k-1}-\lambda^*)\|^2.
        \end{aligned}
    \end{equation}
    Summing~\eqref{eq:fbalm-new-weighted-residual} from $k=k_1+1$ to $k=N$, this yields
   \begin{equation}
        \label{3eq}
    \begin{aligned}
        &\frac{2s-3}{2}\sum_{k=k_1+1}^{N}
        (k-1)^{2-2s}\|g_{k-1}-H(\lambda_{k-1}-\lambda^*)\|^2\\
        &\le
        k_1^{3-2s}\|g_{k_1}-H(\lambda_{k_1}-\lambda^*)\|^2+
        (2\alpha-3)\sum_{k=k_1+1}^{N}
        k^{2-2s}\|H(\lambda_{k-1}-\lambda^*)\|^2\\
        &=
        k_1^{3-2s}\|g_{k_1}-H(\lambda_{k_1}-\lambda^*)\|^2+
        (2\alpha-3)\sum_{j=k_1}^{N-1}(j+1)^{2-2s}
        \|H(\lambda_j-\lambda^*)\|^2\\
        &\le k_1^{3-2s}\|g_{k_1}-H(\lambda_{k_1}-\lambda^*)\|^2+
        (2\alpha-3)\sum_{j=k_1}^{N-1}
        j^{2-2s}\|H(\lambda_j-\lambda^*)\|^2.
    \end{aligned}
    \end{equation}
From~\eqref{H1H1}, letting $N\to+\infty$ in \eqref{3eq}, we get
    \begin{equation*}
        \sum_{k=k_1}^{+\infty}
        k^{2-2s}\|g_k-H(\lambda_k-\lambda^*)\|^2<+\infty,
        \label{eq:your_label11}
    \end{equation*}
    immediately after that, since
    \[
    k^{2-2s}\|g_k\|^2
    \le
    2k^{2-2s}\|g_k-H(\lambda_k-\lambda^*)\|^2
    +
    2k^{2-2s}\|H(\lambda_k-\lambda^*)\|^2,
    \]
    one obtains
    $\displaystyle\sum_{k=k_1}^{+\infty}k^{2-2s}\|g_k\|^2<+\infty$. By the definition of $g_k$ in~\eqref{eq:fbalm-new-scaled-residual}, we have
    \[
    k^{2-2s}\|g_k\|^2
    =
    \frac{(2s-3)^2}{4}
    \left(\frac{k+\alpha-\theta-1}{k}\right)^2\|Ax_k-b\|^2
    \ge \frac{(2s-3)^2}{16}\|Ax_k-b\|^2.
    \]
    Summing this inequality yields
    \begin{equation*}
        \sum_{k=k_1}^{+\infty}\|Ax_k-b\|^2<+\infty.
    \end{equation*}

Next, we prove that $\displaystyle\sum_{k=k_1}^{+\infty}k\|x_k-x_{k-1}\|^2<+\infty$. By $\beta_k=k^{-s}$, $H=AA^T+\delta I\succeq\delta I$ ($\delta>0$),
    and the Cauchy-Schwarz inequality, we obtain
    \begin{equation}\label{uio}
    \begin{aligned}
        &
        \sum_{k=k_1}^{+\infty}
        k\beta_k
        \left|\langle\lambda_k-\lambda^*,Ax_k-b\rangle\right|
    \le\sum_{k=k_1}^{+\infty}k\beta_k\|\lambda_k-\lambda^*\|\,\|Ax_k-b\|
        \\
        &\le\sum_{k=k_1}^{+\infty}\frac{1}{\sqrt{\delta}}\, k^{1-s}\|\lambda_k-\lambda^*\|_H\,\|Ax_k-b\|
        \\
        &\le
        \frac1{\sqrt{\delta}}
        \left(\sum_{k=k_1}^{+\infty}
        k^{2-2s}\|\lambda_k-\lambda^*\|_H^2\right)^{1/2}
        \left(\sum_{k=k_1}^{+\infty}\|Ax_k-b\|^2\right)^{1/2}
        <+\infty.
    \end{aligned}
    \end{equation}
For all \(k\ge k_1\), 
\[
\begin{aligned}
    &k\left(k+\frac32-\theta\right)\beta_k
    -(k+1)(k+2-\theta)\beta_{k+1}
    \\
    &=(k+2-\theta)\bigl[k^{1-s}-(k+1)^{1-s}\bigr]
    -\frac12 k^{1-s}
    \\
    &\ge
    k^{1-s}\left[
    (s-1)\frac{k+2-\theta}{k}
    \left(\frac{k}{k+1}\right)^s-\frac12
    \right],
\end{aligned}
\]
since \(\alpha\ge 2\), we have $\left(\alpha-\frac32\right)\left(k+\frac54-\theta\right)
\ge \frac12\left(\alpha-\frac32\right)k$. Therefore, \eqref{eq:fbalm-new-auxiliary-descent} can be rewritten as
\begin{equation}
        \begin{aligned}
            &\widetilde{\mathcal E}_{k+1}+
            \frac12\left(\alpha-\frac32\right)k\|x_{k+1}-x_k\|^2\\
            &\le
            \widetilde{\mathcal E}_k
            +\left(\alpha-\frac32\right)k\beta_k
            \langle\lambda_k-\lambda^*,Ax_k-b\rangle\\
            &+
            k\left\langle
            \epsilon_k,\,
            \frac12(x_{k+1}-x^*)+(k+1-\theta)(x_{k+1}-x_k)
            \right\rangle.
        \end{aligned}
        \label{eqer1}
    \end{equation}
Summing~\eqref{eqer1} from \(k=k_1\) to \(k=N\), since \(\widetilde{\mathcal E}_{N+1}\) is nonnegative, we arrive at
\begin{equation}
    \label{eq:fbalm-new-increment-bound}
    \begin{aligned}
        &\frac12\left(\alpha-\frac32\right)
        \sum_{k=k_1}^{N}k\|x_{k+1}-x_k\|^2\le
        \widetilde{\mathcal E}_{k_1}
        +\left(\alpha-\frac32\right)
        \sum_{k=k_1}^{N}k\beta_k
        \left|\langle\lambda_k-\lambda^*,Ax_k-b\rangle\right|\\
        & \qquad \qquad \qquad \qquad+
        \sum_{k=k_1}^{N}k
        \left|
        \left\langle
        \epsilon_k,\,
        \frac12(x_{k+1}-x^*)+(k+1-\theta)(x_{k+1}-x_k)
        \right\rangle
        \right|.
    \end{aligned}
\end{equation} 
   Thus, letting \(N\to+\infty\) in \eqref{eq:fbalm-new-increment-bound} and using the boundedness of \(\{x_k\}\) and \(\{y_k\}\), together with \(\sum_{k=1}^{+\infty}k\|\epsilon_k\|<+\infty\) and \eqref{uio}, we obtain
\[\sum_{k=k_1}^{+\infty}k\|x_{k+1}-x_k\|^2<+\infty.
\]
Reindexing with $j=k+1$ and using $j\le 2(j-1)$ for $j\ge2$, we obtain
\[
	\sum_{j=k_1+1}^{+\infty}j\|x_j-x_{j-1}\|^2
	\le 2\sum_{j=k_1+1}^{+\infty}(j-1)\|x_j-x_{j-1}\|^2
	=2\sum_{k=k_1}^{+\infty}k\|x_{k+1}-x_k\|^2
	<+\infty,
\]
which means
\[
	\sum_{k=k_1}^{+\infty}k\|x_k-x_{k-1}\|^2<+\infty.
\]
This completes the proof of~(i).

  From (i) proved above, it follows that
    \[
    \begin{aligned}
        \sum_{k=k_1}^{+\infty}\frac1k\Big[
        &k^{2-s}\bigl(\mathcal L(x_k,\lambda^*)-\mathcal L(x^*,\lambda^*)\bigr)
        +k^2\|x_k-x_{k-1}\|^2\\
        &+k^{3-2s}\|\lambda_{k-1}-\lambda^*\|_H^2
        \Big]<+\infty.
    \end{aligned}
    \]
    Denote $S_k:=k^{2-s}\bigl(\mathcal L(x_k,\lambda^*)-\mathcal L(x^*,\lambda^*)\bigr)
    +k^2\|x_k-x_{k-1}\|^2+k^{3-2s}\|\lambda_{k-1}-\lambda^*\|_H^2$.
    By the saddle point property, $S_k$ is nonnegative.
    If $\displaystyle\liminf_{k\to+\infty}S_k>0$, then there exist a constant $c>0$
    and an integer $l\ge k_1$ such that $S_k\ge c$ for all $k\ge l$, which yields
    \[
        \sum_{k=l}^{+\infty}\frac{S_k}{k}
        \ge c  \sum_{k=l}^{+\infty}\frac1k=+\infty,
    \]
    a contradiction. Thus $\displaystyle\liminf_{k\to+\infty}S_k=0$, and we can choose a
    strictly increasing sequence of indices $\{n_j\}$ such that $S_{n_j}\to0$. Since all terms in $S_k$ are nonnegative, we have
    \begin{equation}\label{876}
       \begin{aligned}
       & n_j^{2-s}
        \bigl(\mathcal L(x_{n_j},\lambda^*)-\mathcal L(x^*,\lambda^*)\bigr)
        \longrightarrow 0,\quad
        n_j\|x_{n_j}-x_{n_j-1}\| \longrightarrow 0\\
         \qquad &\textit{and} \quad n_j^{3-2s}\|\lambda_{n_j-1}-\lambda^*\|_H^2
        \longrightarrow 0.
    \end{aligned} 
    \end{equation}
    By the boundedness of \(\{x_k\}\), we can extract a further subsequence \(\{x_{k_j}\}\) from \(\{x_{n_j}\}\) such that \(x_{k_j}\to\hat{x}\), and the above three limits hold along \(\{k_j\}\). From \(\sum_{k=k_1}^{+\infty}\|Ax_k-b\|^2<+\infty\), we have \(\|Ax_k-b\|\to 0\), which implies \(A\hat{x}=b\).

    By the definition of the Lagrangian function in~\eqref{1.2}, \(Ax^*=b\), and the saddle point property, we have
    \begin{equation}
				|f(x_k)-f(x^*)|
				\le
				\mathcal L(x_k,\lambda^*)-\mathcal L(x^*,\lambda^*)
				+\|\lambda^*\|\|Ax_k-b\|.
				\label{eq:fbalm-new-objective-bound}
			\end{equation}
From Theorem~\ref{th1} and~\eqref{betaeta}, it follows that \(f(x_k)\to f(x^*)\). By the lower semicontinuity of $f$, it follows that \[
f(\hat{x})\le\liminf_{j\to+\infty}f(x_{k_j})=f(x^*).
\]
Since \(f(x^*)\le f(\hat{x})\), it follows that \(f(\hat{x})=f(x^*)\). For any \(x\) and \(\lambda\), we have
\[
\mathcal L(\hat{x},\lambda)
=\mathcal L(\hat{x},\lambda^*)
=\mathcal L(x^*,\lambda^*)\le\mathcal L(x,\lambda^*).
\]
Therefore, \((\hat{x},\lambda^*)\in\Omega\).

Take \((\hat{x},\lambda^*)\) to be a saddle point in~\eqref{3.9}, using \(\beta_k\) and \(\eta_k\) from~\eqref{betaeta}, and set \(k=k_j\). In view of~\eqref{3.4}, \(k_j\|x_{k_j}-x_{k_j-1}\|\to 0\) and \(x_{k_j}\to \hat{x}\), we have \(y_{k_j}\to \hat{x}\). By~\eqref{876}, we obtain
\[
\begin{aligned}
	\mathcal E_{k_j}
	={}&\frac{k_j+1-\theta}{k_j}\,k_j^{2-s}
	\bigl(\mathcal L(x_{k_j},\lambda^*)-\mathcal L(\hat{x},\lambda^*)\bigr)\\
	&+\frac12\|(\alpha-1)(y_{k_j}-\hat{x})\|^2
	+\frac{k_j^{3-2s}}{2s-3}\|\lambda_{k_j-1}-\lambda^*\|_H^2
	\longrightarrow 0.
\end{aligned}
\]
From Theorem~\ref{th1}, we know that the sequence \(\{\mathcal E_k\}\) converges. Since every subsequence of a convergent sequence converges to the same limit, it follows that \(\mathcal E_k\to0\).
 Thus, for all \(k\ge k_1\), we have 
\[
0\le
\frac{k+1-\theta}{k}\,k^{2-s}
\bigl(\mathcal L(x_k,\lambda^*)-\mathcal L(x^*,\lambda^*)\bigr)
\le \mathcal E_k\longrightarrow0.
\]
By the squeeze theorem and \((k+1-\theta)/k\to1\), we obtain
\[
\mathcal L(x_k,\lambda^*)-\mathcal L(x^*,\lambda^*)
=o(k^{s-2}).
\]
Similarly, for all \(k\ge k_1\), we have
\[
0\le \frac{k^{3-2s}}{2s-3}\|\lambda_{k-1}-\lambda^*\|_H^2
\le \mathcal E_k\longrightarrow0.
\]
Combining this with \((k+1)/k\to1\), we obtain
\[
	k^{3/2-s}\|\lambda_k-\lambda^*\|_H\longrightarrow0.
	\]
From \(\|Hv\|\le\sqrt{\|H\|_2}\|v\|_H\), we get
	\[
	k^{3/2-s}\|H(\lambda_k-\lambda^*)\|\longrightarrow0.
	\]
Taking the norm in~\eqref{eq:fbalm-new-residual-recursion} and iterating step by step yields
\[
\begin{aligned}
\|g_k - H(\lambda_k - \lambda^*)\|
&\le \max\Big\{
\|g_{k-1} - H(\lambda_{k-1} - \lambda^*)\|,\;
\|H(\lambda_{k-1} - \lambda^*)\|
\Big\} \\
&\le \max\Big\{
\|g_{k_1} - H(\lambda_{k_1} - \lambda^*)\|,\;
\max_{k_1\le j<k}\|H(\lambda_j - \lambda^*)\|
\Big\}.
\end{aligned}
\]
Take arbitrary \(\varepsilon>0\). For sufficiently large $j$ with \(j<k\), since \(s>3/2\), we have
\[
	k^{3/2-s}\|H(\lambda_j-\lambda^*)\|
	\le j^{3/2-s}\|H(\lambda_j-\lambda^*)\|
	\le\varepsilon.
	\]
    Multiply the above maximum inequality by \(k^{3/2-s}\), by the arbitrariness of \(\varepsilon\), we have $
	k^{3/2-s}\|g_k-H(\lambda_k-\lambda^*)\|\longrightarrow0$.
By the triangle inequality,
\[
k^{3/2-s}\|g_k\|\to0.
\]
From \eqref{eq:fbalm-new-scaled-residual} and \eqref{betaeta},
\[
	k^{1/2}\|Ax_k-b\|
	=\frac{2k}{(2s-3)(k+\alpha-\theta-1)}
	\,k^{3/2-s}\|g_k\|
	\longrightarrow0.
	\]
Thus, we obtain $\|Ax_k-b\|=o(k^{-1/2})$.
By \eqref{eq:fbalm-new-objective-bound}, we obtain
\[
|f(x_k)-f(x^*)|=o(k^{s-2}).
\]
The proof is complete.
\end{proof}

\textcolor{black}{
\begin{remark}
    The parameter inequalities~\eqref{3.7} in Lemma~\ref{lem4}, together with the explicit choices of \(\{\beta_k\}\) and \(\{\eta_k\}\) in~\eqref{betaeta}, are sufficient conditions for establishing the lemmas and theorems proposed in this paper. Algorithm~\ref{fast_balm} may converge under a broader class of parameter sequences, which merits further investigation.
\end{remark}}
    
\section{Numerical experiments}
\label{sec4}
In this section, we present two numerical experiments to evaluate the performance of the proposed Fast-BALM (Algorithm \ref{fast_balm}) compared with some existing algorithms. All experiments were implemented in MATLAB R2020b and executed on a PC equipped with an Intel Core i7-8700 CPU @ 3.20 GHz and 8 GB of RAM.

\textcolor{black}{ 
\subsection{Adaptive adjustment of $\alpha$ and $\theta$ }
\label{sec0}
In this subsection, we develop a dynamic update strategy for the parameters \(\alpha\) and \(\theta\). Since both the primal and dual step-sizes vary with these parameters, fixing \(\alpha\) and \(\theta\) may prevent the algorithm from achieving its best performance. 
Therefore, \(\alpha\) and \(\theta\) can be adjusted adaptively during the iterative process to produce improved iterates. Motivated by the adaptive mechanisms in \cite{29,GoldsteinEtAl2015Adaptive}, we dynamically update the relevant parameters by comparing the scale-normalized primal and dual residuals, so that the two residuals remain at comparable orders of magnitude, thereby improving the practical convergence behavior of the algorithm.
The primal and dual residuals are defined as
\[
\operatorname{pinf}_k := \|Ay_k-b\|_1,
\quad
\operatorname{dinf}_k
:=\operatorname{dist}\!\left(-A^{T}\lambda_k,\partial f(x_k)\right)
,
\]
where \(\operatorname{dist}(\nu,S)\) denotes the distance from a vector \(\nu\) to a set \(S\), measured in the \(\ell_1\)-norm. We dynamically adjust \((\alpha,\theta)\) to maintain a balance between \(\operatorname{pinf}_k\) and \(\operatorname{dinf}_k\). Specifically, at each iteration of Fast-BALM, we first perform an update using the current step-sizes. We then compute the primal and dual residuals and record their \(\ell_1\)-norms as \(\operatorname{pinf}_k\) and \(\operatorname{dinf}_k\), respectively. Let $\rho_k:=\displaystyle\frac{\operatorname{pinf}_k}{\operatorname{dinf}_k}$, the values of \((\alpha_k,\theta_k)\) are determined using the following adaptive rule:
\[
\begin{aligned}
&\text{(i) if } \rho_k \leq \frac{4}{5},\quad
  \theta_k=\min\left\{\frac{\theta_{k-1}}{\xi},\bar{\theta}\right\}
  \text{ and } \alpha_k=\alpha_{k-1};\\
&\text{(ii) if } \rho_k \geq \frac{5}{4},\quad
  \alpha_k=\min\left\{\frac{\alpha_{k-1}}{\xi},\bar{\alpha}\right\}
  \text{ and } \theta_k=\theta_{k-1};\\
&\text{(iii) if } \rho_k\in\left(\frac{4}{5},\frac{5}{4}\right),\quad
  \alpha_k=\alpha_{k-1}
  \text{ and } \theta_k=\theta_{k-1},
\end{aligned}
\]
where \(\xi\in(0,1)\), and \(\bar{\alpha}\) and \(\bar{\theta}\) are upper bounds on \(\alpha\) and \(\theta\), respectively. In our experiments, both upper bounds are set to $
\bar{\alpha}=\bar{\theta}=10^6$.
}

\subsection{Quadratic programming}
\label{sec4.2}
We consider the equality-constrained quadratic programming (QP) problem:
\[
\min_{x \in \mathbb{R}^n} \quad f(x) = \frac{1}{2}x^T Q x + c^T x \quad \text{s.t.} \quad Ax = b,
\]
where $Q \in \mathbb{R}^{n \times n}$ is a symmetric positive semi-definite matrix, $c \in \mathbb{R}^n$, $A \in \mathbb{R}^{m \times n}$ and $b \in \mathbb{R}^m$ are generated from a standard  normal distribution. We construct the matrix $Q = U \Lambda U^T$ via inverse spectral decomposition, where $U$ is a random orthogonal matrix and the diagonal matrix $\Lambda$ contains scalars uniformly distributed in $[0, 10]$ with $\lambda_{\min}(Q) = 0$. The optimal solution $x^*$ and optimal value $f(x^*)$ are obtained using MATLAB's \texttt{quadprog} solver. The primal-dual gap function is defined as
$$\text{PDG} := f(x_k) - f(x^*) + (-Qx^* - c)^T (x_k - x^*).$$

We choose the parameters $\beta_k$ and $\eta_k$ as follows:
\begin{equation}\label{betaeta1}
\displaystyle \beta_k = k^{-1.6}, \quad \eta_k = \frac{\alpha - 1}{\left( 7 - \sum_{i=1}^{k-1} i^{-1.2} \right) k^{0.6}},
\end{equation}
and set $\epsilon_k = \mathbf{0}$.
The iteration process is terminated when the primal-dual gap function $\rm{PDG}<\epsilon$ or the iteration number $K=K_{max}$ where tolerance $\epsilon>0$ and $K_{max}$ is the maximal iteration number.

\textcolor{black}{First, we examine the acceleration benefit of the restart strategy from \cite{30} in Fast-BALM. Let $K$ denote the global iteration number and $p$ the restart period. The extrapolation coefficients and step-size sequences are evaluated using the local index \(j_K=1+\operatorname{mod}(K-1,p)\). This index resets to one every $p$ iterations. The current and previous primal iterates and the current multiplier are retained. Resetting the extrapolation coefficients helps mitigate oscillations induced by inertia in the multiplier update.}

\begin{figure}[H]
    \centering
    \begin{subfigure}[b]{0.48\textwidth}
        \centering
        \includegraphics[width=\textwidth]{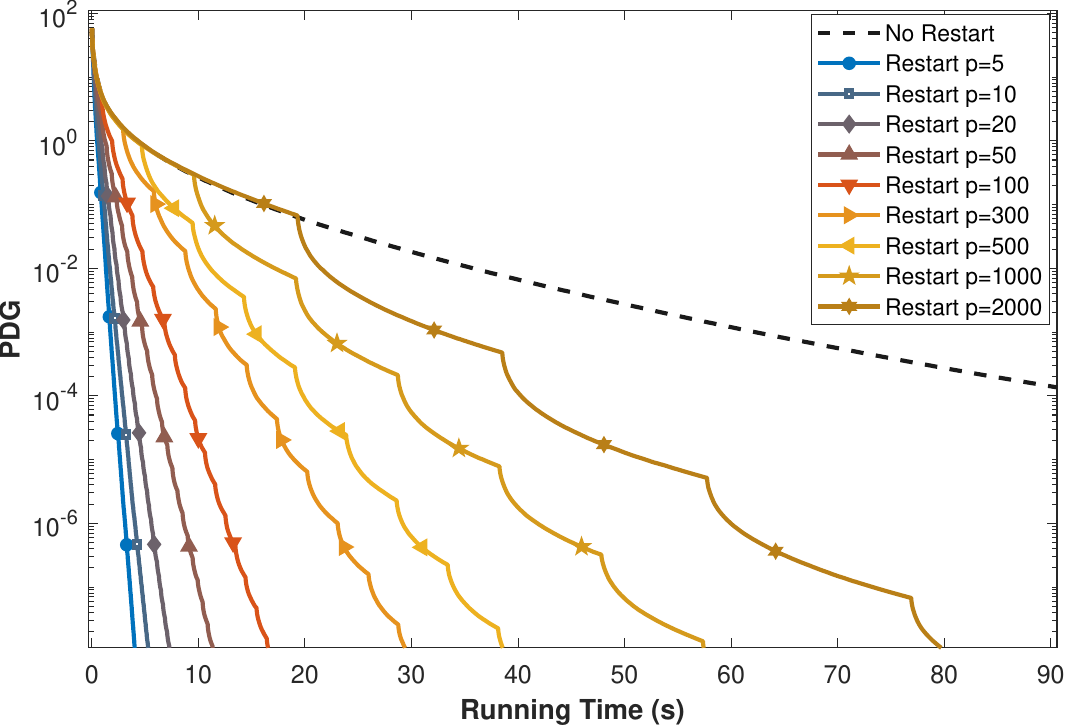}
    \end{subfigure}
    \hfill
    \begin{subfigure}[b]{0.48\textwidth}
        \centering
        \includegraphics[width=\textwidth]{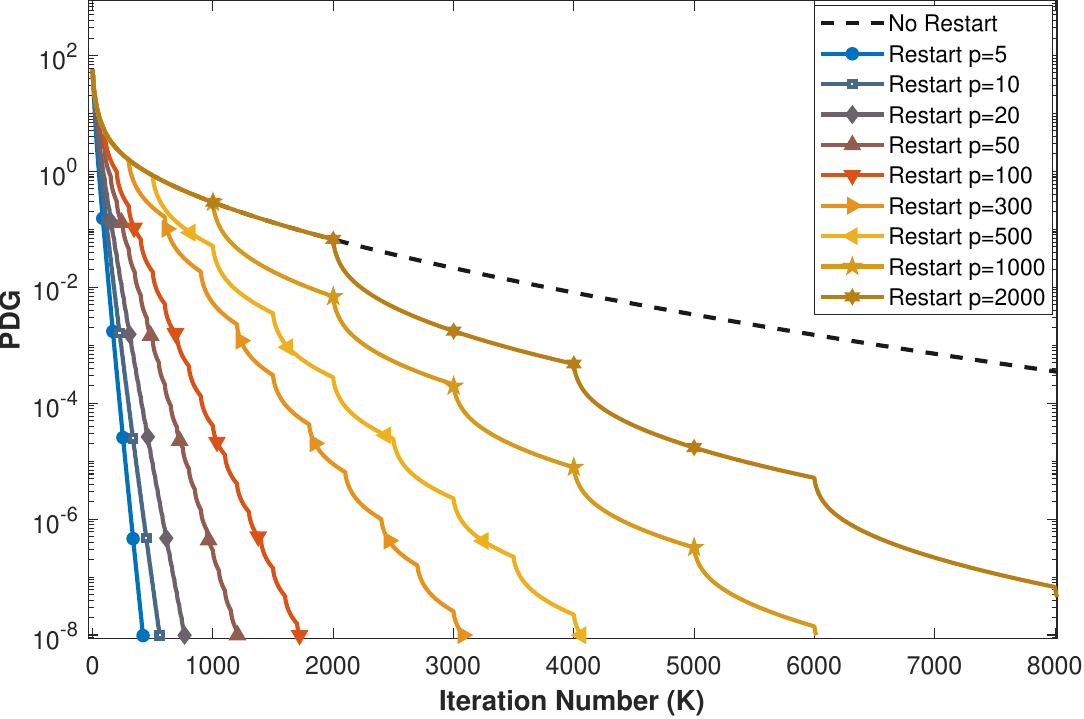}
    \end{subfigure}
    \caption{\textcolor{black}{Convergence of Fast-BALM without restart and with restart periods
$p\in\{5,10,20,50,100,300,500,1000,2000\}$ for $(m,n)=(50,500)$. All schemes use $x_0=\mathbf{0}$, $\lambda_0=\mathbf{0}$, $\alpha=5$, $\theta=2$, $\delta=0.001$, $\epsilon_k=\mathbf{0}$, with $\{\beta_k\},\{\eta_k\}$ chosen as in~\eqref{betaeta1}; iterations stop when $\mathrm{PDG}<10^{-8}$ or at $K_{\max}=10000$.
}}
    \label{fig:restart_comparison}
\end{figure}

\textcolor{black}{We test Fast-BALM and its restarted variants with
\(p\in\{5,10,20,50,100,\)\linebreak
\(\quad 300,500,1000,2000\}\). We set \((m,n)=(50,500)\), \(\alpha=5\), and \(\theta=2\). Each run stops when \(\mathrm{PDG}<10^{-8}\) or the iteration limit \(K_{\max}=10000\) is reached. Figure~\ref{fig:restart_comparison} plots the PDG against iteration number and running time.
Table~\ref{tab:restart_period} reports the iteration number, restart number, and running time averaged over ten randomly generated QP instances of the same size. Across the tested periods, smaller values of $p$ require fewer iterations and less running time on average. Therefore, we adopt \(p=5\) in all subsequent comparisons.}

\begin{table*}[htbp]
    \centering
    \fontsize{9.5}{9.2}\selectfont
    \setlength{\tabcolsep}{2pt}
    \renewcommand{\arraystretch}{1.4}
    \caption{\textcolor{black}{Average iterations (It.), restart numbers (Restarts), and running time (Time, in seconds)
    over ten randomly generated QP instances with $(m,n)=(50,500)$.
    All runs use $\alpha=5$ and $\theta=2$.
    Iterations stop when $\mathrm{PDG}<10^{-8}$ or at $K_{\max}=10000$.}}
    \label{tab:restart_period}
    \begin{tabular}{l c c c c c c c c c c}
        \toprule
        & \multicolumn{1}{c}{\multirow{2}{*}{No restart}} & \multicolumn{9}{c}{$p$} \\
        \cmidrule(lr){3-11}
        & & 5 & 10 & 20 & 50 & 100 & 300 & 500 & 1000 & 2000 \\
        \midrule
        It. & 10000.0 & \textbf{436.3} & 579.9 & 795.9 & 1252.6 & 1793.0 & 3227.4 & 4223.4 & 6149.8 & 8431.5 \\
        Restarts   & 0.0     & 86.7           & 57.6  & 39.4  & 24.6   & 17.6    & 10.4    & 8.3    & 5.9    & 3.6 \\
        Time (s)   & 95.8651 & \textbf{4.1686}& 5.4519& 7.5464&11.8563 &17.1585  &30.3488  &39.6987 &58.3233 &79.7175 \\
        \bottomrule
    \end{tabular}
    \par\smallskip
\end{table*}

In order to determine the parameters for Fast-BALM, we conduct the tests under different combinations of $\alpha\geq 2$ and $\theta\geq 0$. We set $m = 50$, $n = 500$, $\epsilon = 10^{-12}$ and $K_{max}=5000$. For each $\alpha\in \{2,3,\cdots,10\}$ and each $\theta\in \{0,1,\cdots,4\}$ under the condition $\alpha >\theta$, we test ten randomly generated examples and list the average results in Table \ref{tab:grid_search}. The symbol \textquotedblleft---\textquotedblright\; indicates the parameter combination that violates the condition $\alpha > \theta$. From the results shown in Table \ref{tab:grid_search}, we observe that the choice of parameter $\theta$ has little impact on the convergence rate of the algorithm, and the algorithm exhibits favorable performance for choosing the parameter $\alpha$ in the range of approximately 3 to 4. Therefore, we set $\alpha = 3$ and $\theta = 2$ in the following comparison test.

\begin{table}[H]
	\centering
	\caption{Average iterations (It.) and running time (Time, in seconds) of restart Fast-BALM under different parameter combinations ($\alpha, \theta$).}
	\label{tab:grid_search}
	\renewcommand{\arraystretch}{1.2}
	\resizebox{\textwidth}{!}{ 
		\begin{tabular}{c c | c c c c c c c c c}
			\hline\hline
			\multirow{2}{*}{$\theta$} & \multirow{2}{*}{Metric} & \multicolumn{9}{c}{$\alpha$} \\
			\cmidrule{3-11}
			& & 2 & 3 & 4 & 5 & 6 & 7 & 8 & 9 & 10 \\
			\hline
			\multirow{2}{*}{0} & It.   & 785.9  & 439.2  & 455.1  & 652.2  & 828.5  & 996.3  & 1160.1 & 1321.0 & 1480.7 \\
			& Time(s) & 5.5530 & 3.1044 & 3.3541 & 4.5936 & 5.8562 & 7.0231 & 8.1531 & 9.3817 & 10.3732 \\
			\hline
			\multirow{2}{*}{1} & It.   & 773.1  & 432.5  & 452.7  & 652.0  & 828.1  & 995.5  & 1158.9 & 1320.7 & 1480.7 \\
			& Time(s) & 5.4855 & 3.1026 & 3.1901 & 4.5977 & 5.8249 & 7.0300 & 8.2062 & 9.3908 & 10.3283 \\
			\hline
			\multirow{2}{*}{2} & It.   & --- & \textbf{425.6}  & 451.2  & 652.7  & 827.8  & 995.6  & 1158.3 & 1320.4 & 1481.3 \\
			& Time(s) & --- & \textbf{2.9932} & 3.1993 & 4.6025 & 5.8346 & 7.0609 & 8.1513 & 9.1965 & 10.3968 \\
			\hline
			\multirow{2}{*}{3} & It.   & --- & --- & 456.6  & 654.0  & 828.9  & 995.8  & 1159.7 & 1321.0 & 1481.1 \\
			& Time(s) & --- & --- & 3.2189 & 4.6658 & 6.0098 & 7.0095 & 8.1776 & 9.2015 & 10.3424 \\
			\hline
			\multirow{2}{*}{4} & It.   & --- & --- & --- & 655.6  & 830.1  & 996.5  & 1159.9 & 1321.0 & 1481.2 \\
			& Time(s) & --- & --- & --- & 4.8782 & 5.9349 & 7.0081 & 8.1840 & 9.2656 & 10.3462 \\
			\hline\hline
		\end{tabular}
	}
\end{table}

\begin{figure}[H]
    \centering
    \begin{subfigure}[b]{0.48\textwidth}
        \centering
        \includegraphics[width=\textwidth]{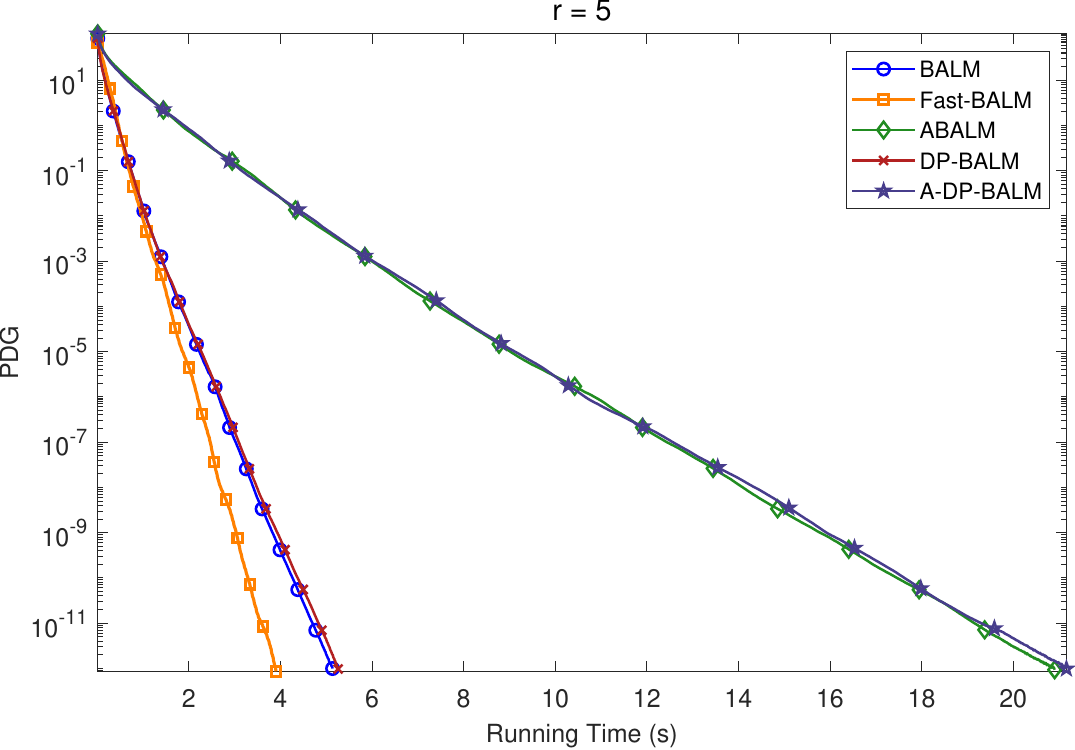}
        \label{fig:r5}
    \end{subfigure}
    \hfill
    \begin{subfigure}[b]{0.48\textwidth}
        \centering
        \includegraphics[width=\textwidth]{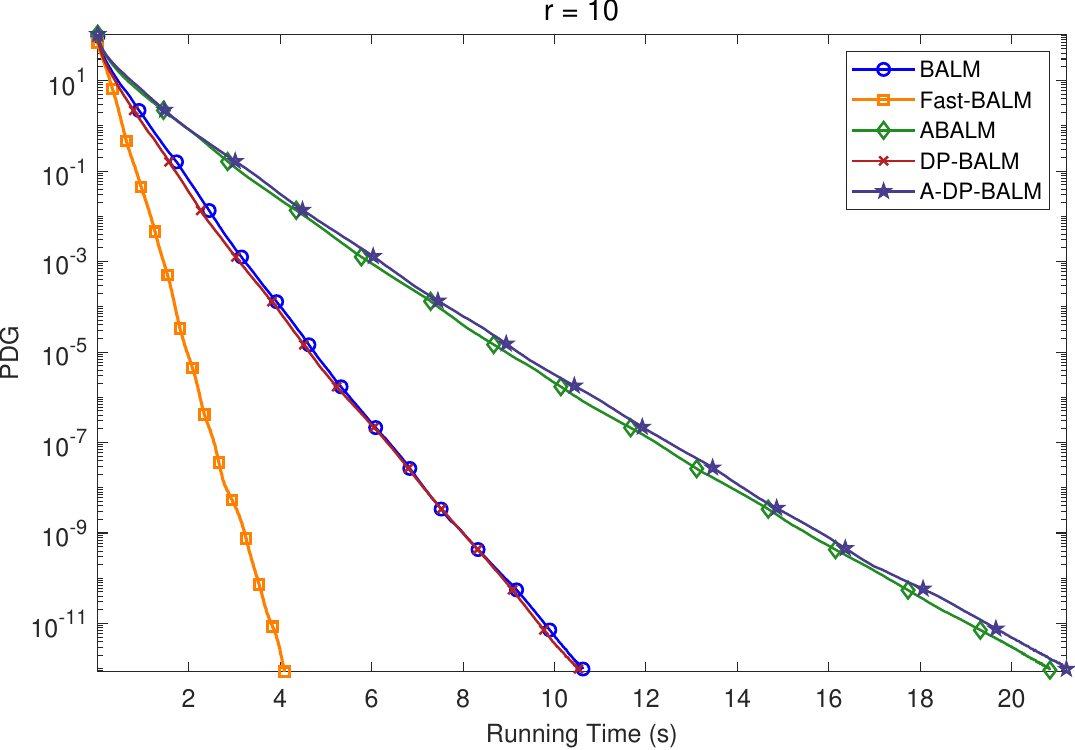}
        \label{fig:r10}
    \end{subfigure}
    
    \vspace{1em}
    
    \begin{subfigure}[b]{0.48\textwidth}
        \centering
        \includegraphics[width=\textwidth]{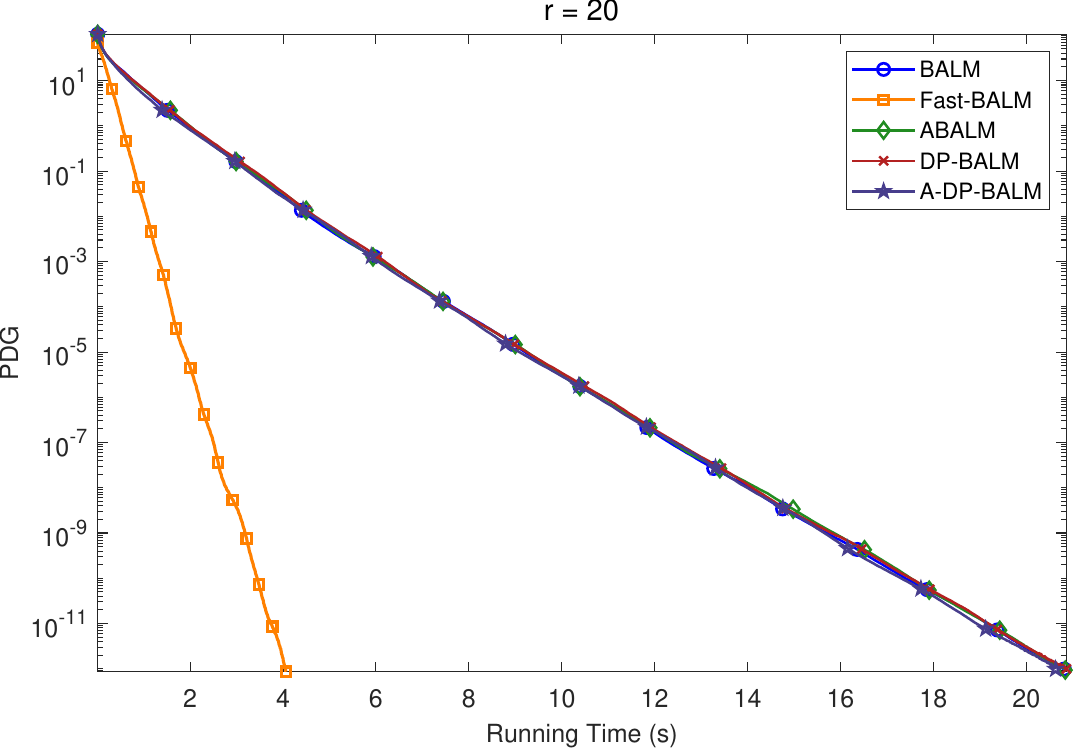}
        \label{fig:r20}
    \end{subfigure}
    \hfill
    \begin{subfigure}[b]{0.48\textwidth}
        \centering
        \includegraphics[width=\textwidth]{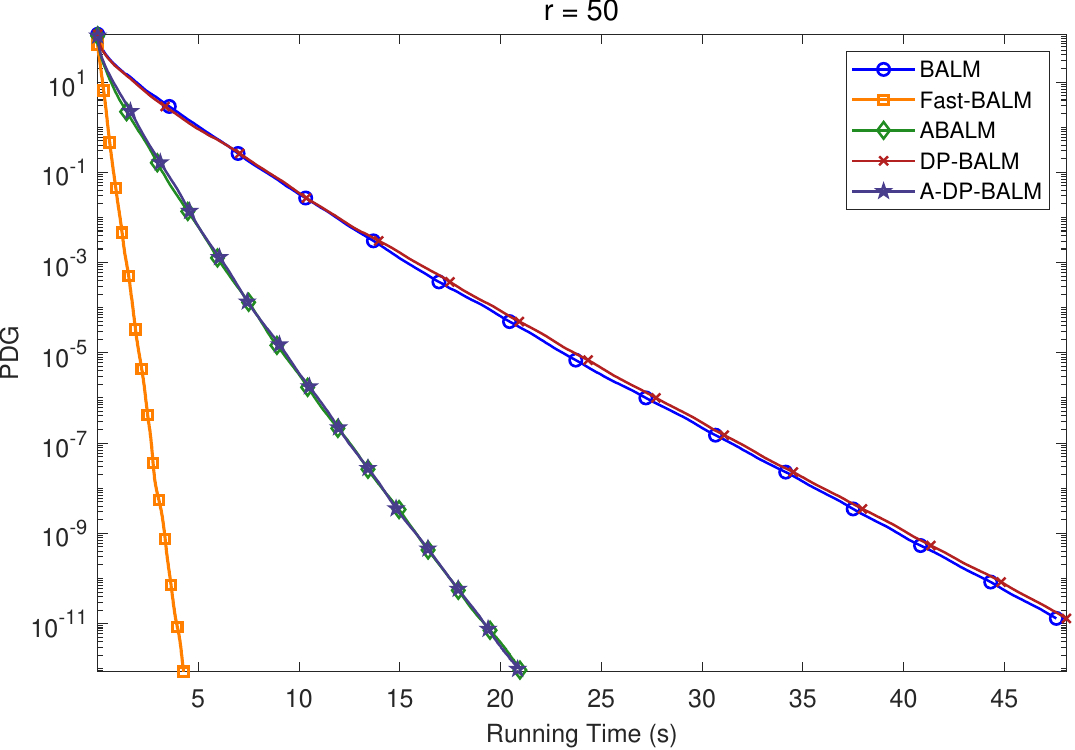}
        \label{fig:r50}
    \end{subfigure}
    \caption{\textcolor{black}{PDG versus running time for BALM, DP-BALM, ABALM, A-DP-BALM, and restart Fast-BALM with \((m,n)=(50,500)\). Restart Fast-BALM uses \(\epsilon_k=\mathbf{0}\), \(p=5\), and \(\{\beta_k\},\{\eta_k\}\) from~\eqref{betaeta1}. All methods use \(\delta=0.001\), \(x_0=\mathbf{0}\), \(\lambda_0=\mathbf{0}\), with termination at \(\mathrm{PDG}<10^{-12}\) or \(K_{\max}=5000\).}}
    \label{fig:convergence_curves}
\end{figure}

Subsequently, we compare the performance of restart Fast-BALM with BALM, DP-BALM, ABALM and A-DP-BALM for solving the QP problem. We present the corresponding parameters in above algorithms with a unified setting $\delta = 0.001$:
\begin{enumerate}[(1)]
    \item {BALM}: Balanced augmented Lagrangian method~\eqref{4} (see~\cite{13}) with \(r = \{5, 10, 20, 50\}\);
    \item {DP-BALM}: Dual-Primal balanced augmented Lagrangian method~\eqref{a} (see~\cite{14}) with \(r = \{5, 10, 20, 50\}\);
    \item {ABALM}: Accelerated balanced augmented Lagrangian method~\eqref{6} (see~\cite{25}) with $r_k = \mu(k+1)/3 + 20$ and $\mu = 0$;
    \item {A-DP-BALM}: Accelerated dual-primal balanced augmented Lagrangian method (see~\cite{25}) with $r_k = \mu(k+1)/3 + 20$ and $\mu = 0$;
    \item {Fast-BALM}: Algorithm~\ref{fast_balm} with $\alpha = 3$ and $\theta = 2$.
\end{enumerate}
Figure \ref{fig:convergence_curves} plots the convergence of the PDG versus running time. As theoretically expected from their computational complexities, the curves of BALM and DP-BALM almost overlap, as do those of ABALM and A-DP-BALM (see~\cite{25}). From Figure \ref{fig:convergence_curves}, we can observe that Fast-BALM performs better than other algorithms.

Furthermore, for penalty parameters \(r = \{5, 10, 20, 50\}\) and tolerance \(\epsilon = \{10^{-4}, 10^{-8}, 10^{-12}\}\), we test 10 randomly generated instances and summarize the average iterations (It.), the total running time (Time, in seconds), and PDG in Table~\ref{tab:comparison}. From Table~\ref{tab:comparison}, we can observe that restart Fast-BALM performs well in terms of both running time and iteration number. Specifically, comparing the results between \(\epsilon = 10^{-4}\) and \(\epsilon = 10^{-12}\) reveals that when the precision requirement increases drastically, Fast-BALM incurs only a marginal increase in iterations, maintaining a rapid and steep descent.

\begin{table}[H]
\centering
\renewcommand{\arraystretch}{1.1} 
\caption{The detailed statistical results are summarized.}
\label{tab:comparison}
\resizebox{\textwidth}{!}{
    \begin{tabular}{l l l | *{5}{c}}
      \hline
      \multicolumn{1}{c}{r} & \multicolumn{1}{c}{$\epsilon$} & \multicolumn{1}{c}{Metric} & \textbf{Fast-BALM} & ABALM & A-DP-BALM & BALM & DP-BALM \\
      \hline

\multirow{9}{*}{5} & \multirow{3}{*}{$10^{-4}$} & It.     & 169.5      & 679.7      & 679.7      & 170.9      & 170.8 \\
                   &                            & Time(s) & 1.3341     & 5.3252     & 5.3007     & 1.3419     & 1.3432 \\
                   &                            & PDG     & 9.4935e-05 & 9.8902e-05 & 9.8875e-05 & 9.6322e-05 & 9.6944e-05 \\
\cmidrule{2-8} 
 & \multirow{3}{*}{$10^{-8}$} & It.     & 295.4      & 1271.9     & 1271.9     & 319.1      & 319.1 \\
                   &                            & Time(s) & 2.1175     & 9.0792     & 9.0203     & 2.2773     & 2.2607 \\
                   &                            & PDG     & 9.3679e-09 & 9.9050e-09 & 9.9012e-09 & 9.6521e-09 & 9.6213e-09 \\
\cmidrule{2-8}
 & \multirow{3}{*}{$10^{-12}$} & It.    & 425.6      & 1873.8     & 1874.8     & 470.0      & 469.8 \\
                   &                            & Time(s) & 3.0115     & 13.1554    & 13.2240    & 3.3039     & 3.3320 \\
                   &                            & PDG     & 9.4900e-13 & 9.8295e-13 & 9.8210e-13 & 9.7366e-13 & 9.5966e-13 \\
\hline\hline

\multirow{9}{*}{10} & \multirow{3}{*}{$10^{-4}$} & It.    & 169.5      & 679.7      & 679.7      & 340.8      & 340.7 \\
                   &                            & Time(s) & 1.1853     & 4.7600     & 4.7424     & 2.4179     & 2.3942 \\
                   &                            & PDG     & 9.4935e-05 & 9.8902e-05 & 9.8875e-05 & 9.8328e-05 & 9.8517e-05 \\
\cmidrule{2-8}
 & \multirow{3}{*}{$10^{-8}$} & It.     & 295.4      & 1271.9     & 1271.9     & 637.4      & 637.4 \\
                   &                            & Time(s) & 2.0733     & 8.9013     & 9.1009     & 4.4954     & 4.5093 \\
                   &                            & PDG     & 9.3679e-09 & 9.9050e-09 & 9.9012e-09 & 9.8568e-09 & 9.8414e-09 \\
\cmidrule{2-8}
 & \multirow{3}{*}{$10^{-12}$} & It.    & 425.6      & 1873.8     & 1874.8     & 939.9      & 940.0 \\
                   &                            & Time(s) & 3.0217     & 13.1305    & 13.1518    & 6.5778     & 6.5103 \\
                   &                            & PDG     & 9.4900e-13 & 9.8295e-13 & 9.8210e-13 & 9.7738e-13 & 9.7347e-13 \\
\hline\hline

\multirow{9}{*}{20} & \multirow{3}{*}{$10^{-4}$} & It.    & 169.5      & 679.7      & 679.7      & 679.7      & 679.7 \\
                   &                            & Time(s) & 1.1760     & 4.7271     & 4.7070     & 4.6904     & 4.7104 \\
                   &                            & PDG     & 9.4935e-05 & 9.8902e-05 & 9.8875e-05 & 9.8902e-05 & 9.8848e-05 \\
\cmidrule{2-8}
 & \multirow{3}{*}{$10^{-8}$} & It.     & 295.4      & 1271.9     & 1271.9     & 1271.9     & 1271.8 \\
                   &                            & Time(s) & 2.1023     & 8.9246     & 8.8969     & 8.9478     & 8.9738 \\
                   &                            & PDG     & 9.3679e-09 & 9.9050e-09 & 9.9012e-09 & 9.9050e-09 & 9.9163e-09 \\
\cmidrule{2-8}
 & \multirow{3}{*}{$10^{-12}$} & It.    & 425.6      & 1873.8     & 1874.8     & 1874.9     & 1874.5 \\
                   &                            & Time(s) & 3.1871     & 14.1071    & 14.0641    & 14.0622    & 14.3026 \\
                   &                            & PDG     & 9.4900e-13 & 9.8295e-13 & 9.8210e-13 & 9.7319e-13 & 9.7500e-13 \\
\hline\hline

\multirow{9}{*}{50} & \multirow{3}{*}{$10^{-4}$} & It.    & 169.5      & 679.7      & 679.7      & 1694.9     & 1694.9 \\
                   &                            & Time(s) & 1.3659     & 5.4060     & 5.4428     & 13.4502    & 13.5223 \\
                   &                            & PDG     & 9.4935e-05 & 9.8902e-05 & 9.8875e-05 & 9.9632e-05 & 9.9610e-05 \\
\cmidrule{2-8}
 & \multirow{3}{*}{$10^{-8}$} & It.     & 295.4      & 1271.9     & 1271.9     & ---        & --- \\
                   &                            & Time(s) & 2.3493     & 10.1290    & 10.1761    & 25.3858    & 25.3096 \\
                   &                            & PDG     & 9.3679e-09 & 9.9050e-09 & 9.9012e-09 & 1.0004e-08 & 1.0001e-08 \\
\cmidrule{2-8}
 & \multirow{3}{*}{$10^{-12}$} & It.    & 425.6      & 1873.8     & 1874.8     & ---        & --- \\
                   &                            & Time(s) & 3.4704     & 15.0809    & 14.9305    & 34.4932    & 34.4870 \\
                   &                            & PDG     & 9.4900e-13 & 9.8295e-13 & 9.8210e-13 & 1.0376e-09 & 1.0377e-09 \\
\hline\hline

\hline
\end{tabular}%
}

\vspace{2pt}

\begin{minipage}{\textwidth}
\footnotesize
\raggedright
\textcolor{black}{Within the table, the symbol ``\textemdash'' denotes that the maximum iteration number was reached before the stopping criterion could be satisfied.}
\end{minipage}

\end{table}

\textcolor{black}{We further evaluate the computational performance of the algorithms on large-scale problems with \(m=500,n=2000,5000\). Three additional algorithms are included for comparison: ADMM, Chambolle-Pock~\cite{17}, and Fast-BALM with adaptive parameters, in which \((\alpha,\theta)\) are adjusted dynamically (Fast-BALM adaptive).
 The ADMM iteration scheme is as follows:
\[
\left\{
\begin{aligned}
x_{k+1} &= \arg\min_x \left\{ \frac{1}{2}x^T Q x + c^T x + (\lambda_k)^T (x - z_k) + \frac{\rho}{2} \|x - z_k\|^2 \right\}, \\
z_{k+1} &= \operatorname{Proj}_{\{z: Az=b\}} \left( x_{k+1} + \frac{\lambda_k}{\rho} \right), \\
\lambda_{k+1} &= \lambda_k + \rho (x_{k+1} - z_{k+1}).
\end{aligned}
\right.
\]
where the penalty parameter \(\rho>0\). For the Chambolle-Pock method, we first compute the spectral norm of \(A\), denoted by \(L=\|A\|_2\), and then choose the normalized primal and dual step-sizes as $
\tau=\frac{1}{L},\sigma=\frac{0.99}{L}$; the penalty parameters for BALM and DP-BALM are both set to \(r=10\), while the penalty parameter for ADMM is set to \(\rho=10\).}
\begin{figure}[H]
    \centering
    \begin{subfigure}[b]{0.48\textwidth}
        \centering
        \includegraphics[width=\textwidth]{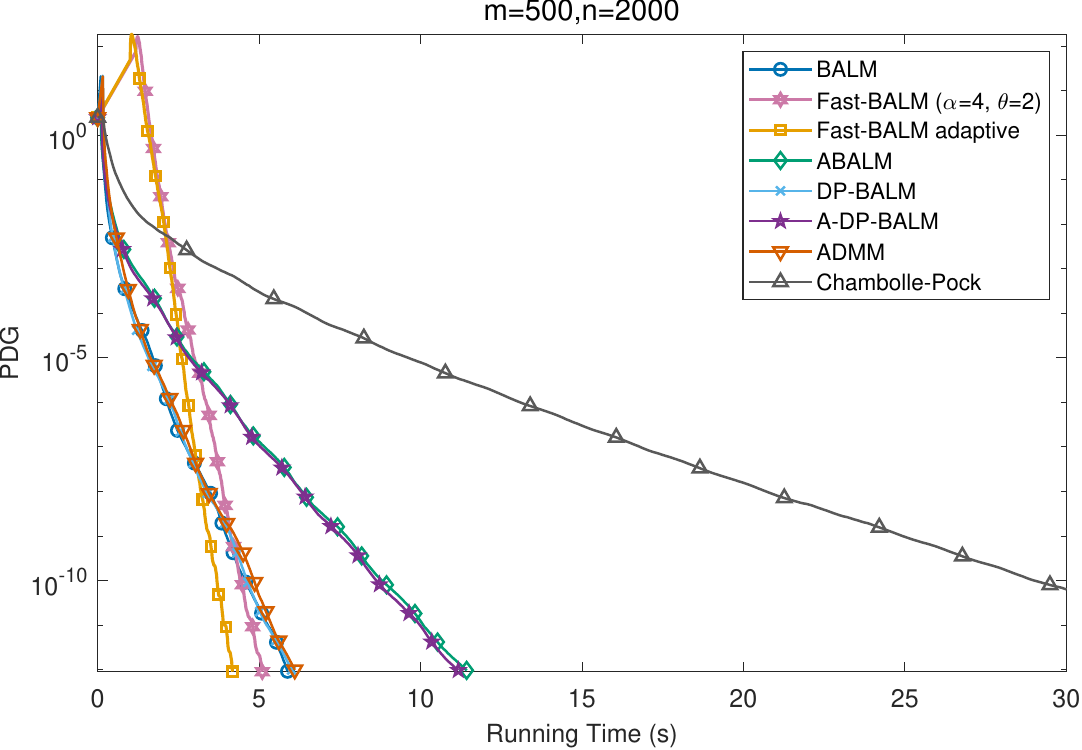}
        \label{fig:m500n2000}
    \end{subfigure}
    \hfill
    \begin{subfigure}[b]{0.48\textwidth}
        \centering
        \includegraphics[width=\textwidth]{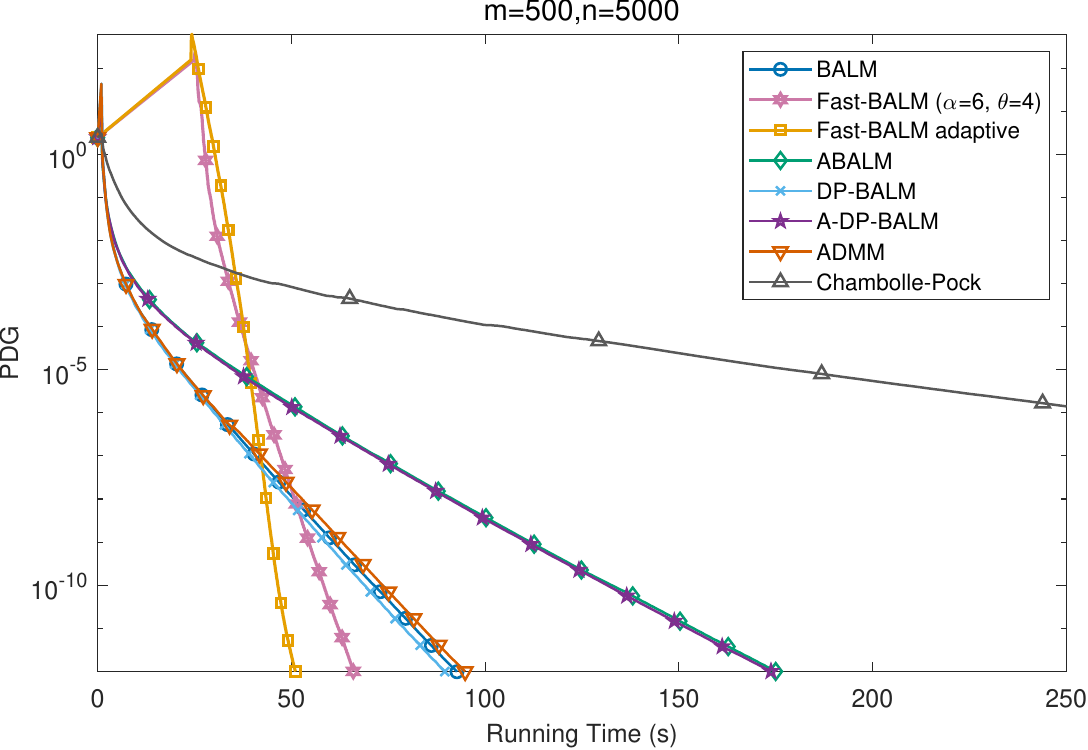}
        \label{fig:m500n5000}
    \end{subfigure}
\caption{\textcolor{black}{PDG versus running time for \((m,n)=(500,2000)\) and \((500,5000)\) in the left and right plots, respectively. All methods are initialized with \(x_0=\mathbf{0}\) and \(\lambda_0=\mathbf{0}\) and terminate when $\mathrm{PDG}<10^{-12}$ or \(K_{\max}=5000\) is reached. The Fast-BALM adaptive starts from \((\alpha_0,\theta_0)=(2,0)\) with \(\xi=0.998\), following Section~\ref{sec0}. Both variants use \(p=5\), \(\delta=0.001\), \(\epsilon_k=\mathbf{0}\), with \(\{\beta_k\},\{\eta_k\}\) chosen as in~\eqref{betaeta1}.}}
    \label{fig:large_scale_comparison}
\end{figure}
\textcolor{black}{
As shown in Figure \ref{fig:large_scale_comparison}, for large-scale problems, Fast‑BALM may require some time for the eigendecomposition of $Q$ at the initial stage, but its overall convergence performance is superior to that of the other algorithms. In addition, the figure indicates that  dynamically adjusting the parameters $(\alpha,\theta)$ has a positive effect on accelerating the convergence of Fast-BALM.}

\subsection{\(\ell_1\)-\(\ell_2\) minimization}
\label{sec4.3}
Consider the following \(\ell_1\)-\(\ell_2\) minimization problem:
\[
    \min_{x \in \mathbb{R}^n} \|x\|_1 + \frac{\mu}{2}\|x\|_2^2 \quad \text{s.t.} \quad Ax = b,
\]
where \(A \in \mathbb{R}^{m \times n}\), \(b \in \mathbb{R}^m\), and we set \(m = 2570\), \(n = 3000\), and \(\mu = 1\). Generate matrix \( A \) by independently sampling its entries from a standard normal distribution, with its columns subsequently \( \ell_2 \)-normalized. The original solution (signal) \( x^* \in \mathbb{R}^n \) is generated by the Gaussian distribution \( \mathcal{N}(0, 1) \) with 10\% nonzero elements. The noise \( \epsilon \) is generated with each component independently following \( \mathcal{N}(0, 10^{-6}) \), and the observation is formulated as \( b = Ax^* + \epsilon \). We assess algorithmic performance using running time (in seconds), relative error $\frac{\|x_k - x^*\|}{\|x^*\|}$, residual $\|Ax_k - b\|$, and matrix-vector operations (MV Ops). 

Table~\ref{tab:rid_search} presents the performance of the restart Fast-BALM under different parameter combinations \((\alpha,\theta)\). It is evident that the algorithm maintains good and stable performance when \(\alpha\in[9,13]\) and \(\theta\in[2,4]\).

\begin{table}[H]
    \centering
    \footnotesize 
    \caption{Average MV Ops and running time (s) of restart Fast-BALM under different parameter combinations ($\alpha, \theta$). The algorithm terminates when the residual falls below the stopping tolerance of $10^{-4}$ or reaches the maximum limit of $10000$ iterations.}
    \label{tab:rid_search}
    \renewcommand{\arraystretch}{1.0} 
    \begin{tabular}{c c | c c c c c c c}
      \toprule
      \multirow{2}{*}{$\theta$} & \multirow{2}{*}{Metric} & \multicolumn{7}{c}{$\alpha$} \\
      \cmidrule{3-9}
      & & 7 & 9 & 11 & 13 & 15 & 17 & 19 \\
      \midrule 
        \multirow{2}{*}{2} & MV Ops  & 1537.2 & 1195.6 & \textbf{1107.6} & 1197.8 & 1335.2 & 1382.4 & 1464.2 \\
                           & Time(s) & 15.93  & 12.18  & \textbf{11.27}  & 12.26  & 13.68  & 14.10  & 14.98 \\
        \midrule
        \multirow{2}{*}{3} & MV Ops  & 1535.2 & 1196.6 & \textbf{1115.6} & 1206.6 & 1339.8 & 1385.6 & 1472.8 \\
                           & Time(s) & 15.60  & 12.22  & \textbf{11.38}  & 12.35  & 13.86  & 14.35  & 15.21 \\
        \midrule
        \multirow{2}{*}{4} & MV Ops  & 1536.4 & 1202.8 & \textbf{1127.2} & 1221.8 & 1344.2 & 1390.6 & 1480.6 \\
                           & Time(s) & 15.71  & 12.61  & \textbf{11.63}  & 12.85  & 13.91  & 14.38  & 15.26 \\
        \bottomrule 
    \end{tabular}
\end{table}

\begin{figure}[H]
    \centering
    \begin{subfigure}{0.48\textwidth}
        \centering
        \includegraphics[width=\linewidth]{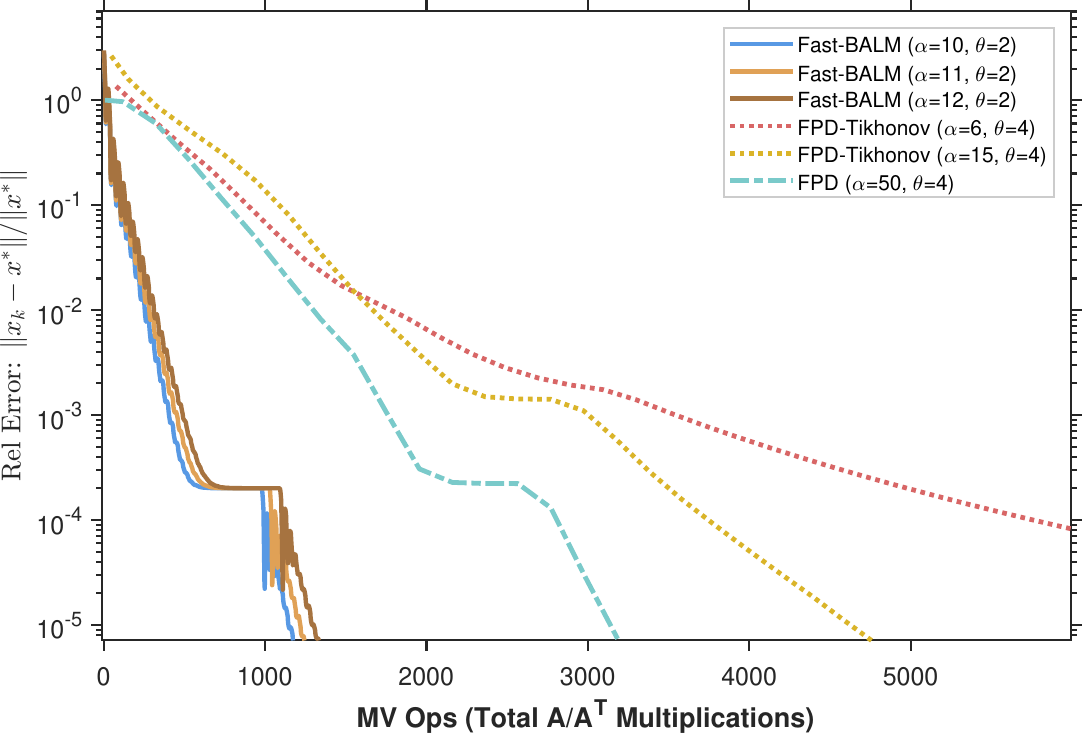}
        \label{fig:rel_error}
    \end{subfigure}\hfill
    \begin{subfigure}{0.48\textwidth}
        \centering
        \includegraphics[width=\linewidth]{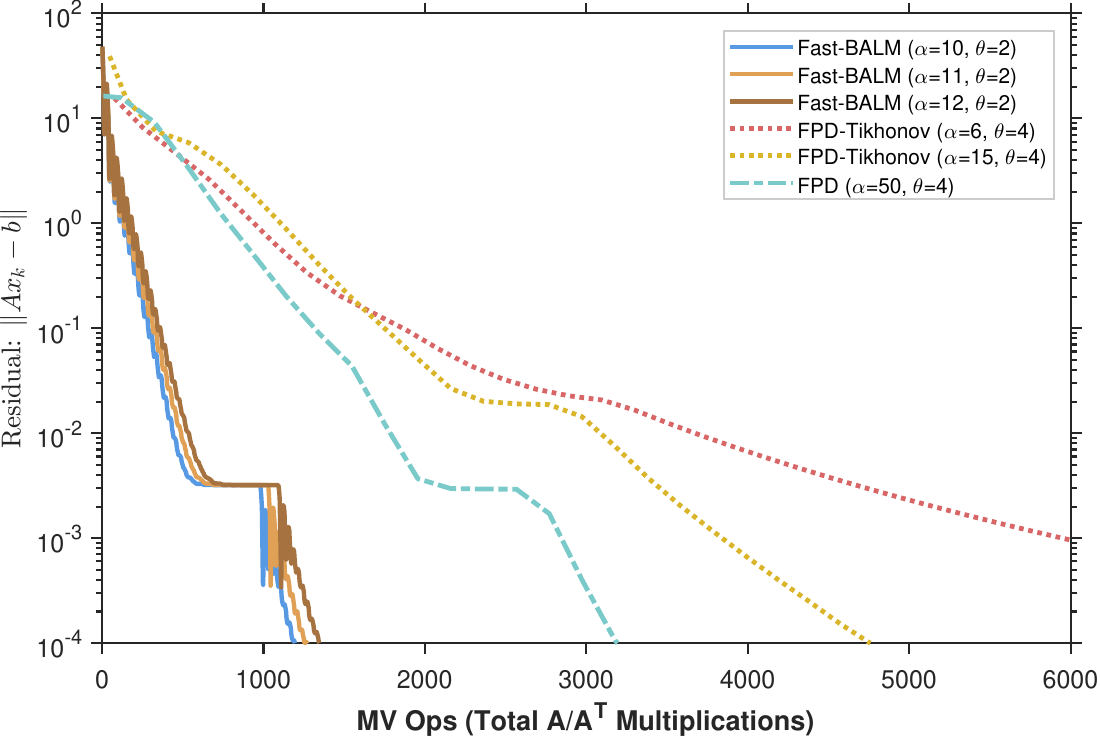}
        \label{fig:residual}
    \end{subfigure}
    
    \caption{\textcolor{black}{Convergence comparison of restart Fast-BALM, FPD-Tikhonov, and FPD for \((m,n)=(2570,3000)\). All methods start from \(x_0=\mathbf{1}\) and \(\lambda_0=\mathbf{0}\). For restart Fast-BALM, \(p=5\), and \(\{\beta_k\},\{\eta_k\}\) are chosen as in~\eqref{betaeta1}; it terminates when \(\|Ax_k-b\|<10^{-4}\) or at \(K_{\max}=10000\). FPD and FPD-Tikhonov use 100 outer iterations, each with at most 100 inner FISTA iterations.}}
    \label{fig:convergence}
\end{figure}

In Figure \ref{fig:convergence}, we compare restart Fast-BALM against several first-order methods. The parameters settings are as follows:
\begin{enumerate}[(1)]
    \item {FPD}: Fast primal-dual algorithm \eqref{44} (see \cite{22}) with $\alpha = 50$, $\theta = 4$, and $\epsilon_k = \mathbf{0}$. 
    \item {FPD-Tikhonov}: Fast primal-dual algorithm with Tikhonov regularization (see \cite{31}) with $\alpha =  \{6,15\}$, $\theta = 4$, and $\epsilon_k = k^{-3}$.
    \item {Fast-BALM}: Algorithm \ref{fast_balm} with $\alpha = \{10,11,12\}$, $\theta = 2$, $\epsilon_k = \mathbf{0}$, and a maximum of $10000$ iterations. The parameters $\beta_k$ and $\eta_k$ follow from \eqref{betaeta1}.
\end{enumerate}
Both FPD and FPD-Tikhonov are configured to execute $100$ outer iterations, with the inner FISTA \cite{32} subproblem capped at $100$ iterations (see \cite{22,31}).

For the $\ell_1$-$\ell_2$ minimization problem, we also test ten randomly generated instances for each algorithm, as summarized in Table~\ref{tab:l1l2_results}. Combining the experimental results from Figure \ref{fig:convergence} and Table~\ref{tab:l1l2_results}, our restart Fast-BALM  achieves superior performance in terms of running time and MV Ops.
\begin{table}[H]
    \centering
    \footnotesize 
    \caption{Performance comparison of different algorithms for \(\ell_1\)-\(\ell_2\) minimization.}
    \label{tab:l1l2_results}
    \renewcommand{\arraystretch}{1.0} 
    \begin{tabular}{l c c}
        \toprule
        \textbf{Algorithm} & \textbf{MV Ops} & \textbf{Time (s)} \\
        \midrule  
        Fast-BALM (\(\alpha=10, \theta=2\)) & 1134.2 & 11.79 \\
        Fast-BALM (\(\alpha=11, \theta=2\)) & \textbf{1107.6} & \textbf{11.42} \\
        Fast-BALM (\(\alpha=12, \theta=2\)) & 1134.6 & 11.67 \\
        \midrule
        FPD-Tikhonov (\(\alpha=6, \theta=4\))   & 11515.1 & 42.76 \\
        FPD-Tikhonov (\(\alpha=15, \theta=4\))  & 6736.9  & 25.64 \\
        FPD (\(\alpha=50, \theta=4\))      & 3270.0  & 12.32 \\
        \bottomrule
    \end{tabular}
\end{table}

\begin{figure}[H]
    \centering

    \begin{subfigure}[b]{0.48\textwidth}
        \centering
        \includegraphics[width=\linewidth]{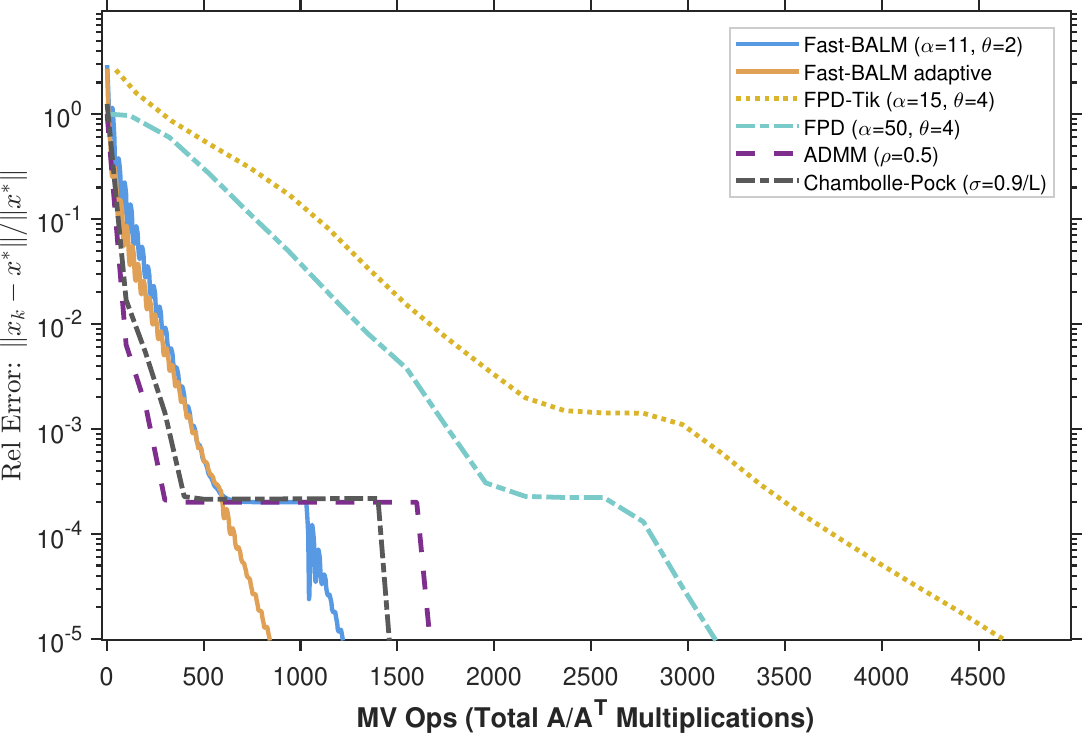}
        \label{fig:rel_error_new}
    \end{subfigure}
    \hfill
    \begin{subfigure}[b]{0.48\textwidth}
        \centering
        \includegraphics[width=\linewidth]{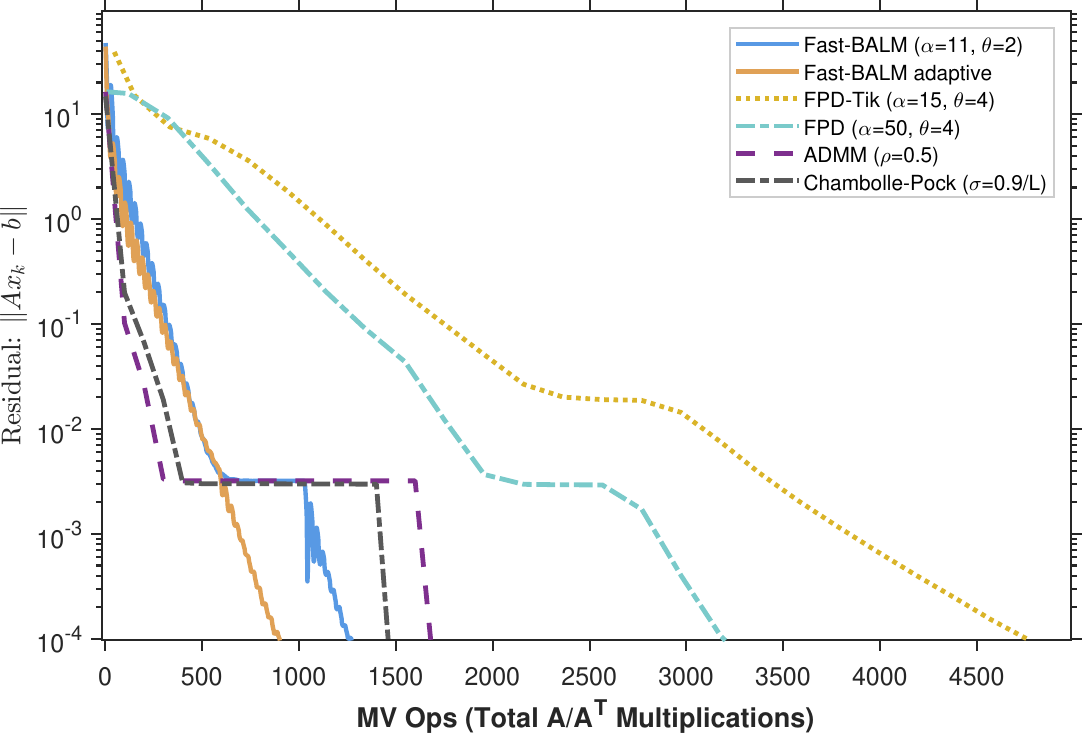}
        \label{fig:residual_new}
    \end{subfigure}

    \caption{\textcolor{black}{Convergence comparison of fixed-parameter Fast-BALM, Fast-BALM adaptive, FPD-Tikhonov, FPD, ADMM, and Chambolle-Pock for \((m,n)=(2570,3000)\). All methods are initialized with \(x_0=\mathbf{1}\) and \(\lambda_0=\mathbf{0}\). Adaptive Fast-BALM starts from \((\alpha_0,\theta_0)=(6,0)\) and follows the strategy in Section~\ref{sec0} with \(\xi=0.96\). Both Fast-BALM variants use \(p=5\) and \(\beta_k\) and \(\eta_k\) chosen as in~\eqref{betaeta1}. Both terminate when \(\|Ax_k-b\|<10^{-4}\) or after \(10{,}000\) iterations.}}
    \label{fig111:convergence}
\end{figure}

\textcolor{black}{
We next evaluate the numerical performance of the adaptive Fast-BALM under the dynamic parameter adjustment strategy, with ADMM and Chambolle-Pock \cite{17} method included as benchmark algorithms. For ADMM, the penalty parameter is set to \(\rho=0.5\). For the Chambolle-Pock method, we set $\tau=\frac{1}{L},\sigma=\frac{0.9}{L}$. The parameter settings for all other algorithms remain the same as those used in the preceding experiments. The experimental results are shown in Figure \ref{fig111:convergence}. }

\section{Conclusion}
\label{sec5}
In this paper, we present a fast balanced augmented Lagrangian method (Algorithm~\ref{fast_balm}) that accelerates both the primal and dual variables simultaneously for solving linearly constrained convex optimization problems. \textcolor{black}{Fast-BALM achieves a convergence rate of \(o(k^{s-2})\) for the function value residual, and its feasibility violation converges at the rate \(o(k^{-1/2})\) under suitable conditions.} Numerical experiments  demonstrate that the proposed algorithm achieves superior performance over some existing methods under restart strategy.

It is worth noting that the specific convergence rate of our algorithm depends closely on the choices of parameters \(\beta_k\) and \(\eta_k\). Investigating a systematic framework for parameter selection is a valuable direction for future work.

\section*{Declaration of Competing Interest}

The authors declare that they have no known competing financial interests or personal relationships that could have appeared to influence the work reported in this paper.

\section*{Acknowledgements}
The authors sincerely thank the editor and the anonymous reviewers for their constructive comments and valuable suggestions, which have significantly improved the quality of this manuscript. Furthermore, the authors thank ChatGPT for its assistance during the revision process.

\section*{Funding}
This work was supported by the Graduate Research Innovation Project of Civil Aviation University of China (Grant No. 2025YJSKC06001).

\bibliographystyle{mystyle} 
\bibliography{refs}               

@article{1,
  author       = {Goldstein, T. and O'Donoghue, B. and Setzer, S. and Baraniuk, R.},
  title        = {Fast alternating direction optimization methods},
  journal      = {SIAM Journal on Imaging Sciences},
  volume       = {7},
  number       = {3},
  pages        = {1588--1623},
  year         = {2014}
}

@article{2,
  author       = {Boyd, S. and Parikh, N. and Chu, E. and Peleato, B. and Eckstein, J.},
  title        = {Distributed optimization and statistical learning via the alternating direction method of multipliers},
  journal      = {Foundations and Trends in Machine Learning},
  volume       = {3},
  number       = {1},
  pages        = {1--122},
  year         = {2011}
}

@article{3,
  author       = {Yang, J. and Zhang, Y.},
  title        = {Alternating direction algorithms for {$\ell_1$}-problems in compressive sensing},
  journal      = {SIAM Journal on Scientific Computing},
  volume       = {33},
  number       = {1},
  pages        = {250--278},
  year         = {2011}
}

@book{4,
  author       = {Lin, Z. and Li, H. and Fang, C.},
  title        = {Accelerated Optimization for Machine Learning: First-Order Algorithms},
  publisher    = {Springer},
  address      = {Singapore},
  year         = {2020}
}

@article{5,
  author       = {Shi, G. and Johansson, K. H.},
  title        = {Randomized optimal consensus of multi-agent systems},
  journal      = {Automatica},
  volume       = {48},
  number       = {12},
  pages        = {3018--3030},
  year         = {2012}
}

@article{6,
  author       = {Madan, R. and Lall, S.},
  title        = {Distributed algorithms for maximum lifetime routing in wireless sensor networks},
  journal      = {IEEE Transactions on Wireless Communications},
  volume       = {5},
  number       = {8},
  pages        = {2185--2193},
  year         = {2006}
}

@article{7,
  author       = {Zeng, X. and Yi, P. and Hong, Y. and Xie, L.},
  title        = {Distributed continuous-time algorithms for nonsmooth extended monotropic optimization problems},
  journal      = {SIAM Journal on Control and Optimization},
  volume       = {56},
  number       = {6},
  pages        = {3973--3993},
  year         = {2018}
}

@article{8,
  author       = {Hestenes, M. R.},
  title        = {Multiplier and gradient methods},
  journal      = {Journal of Optimization Theory and Applications},
  volume       = {4},
  number       = {5},
  pages        = {303--320},
  year         = {1969}
}

@incollection{9,
  author       = {Powell, M. J. D.},
  title        = {A method for nonlinear constraints in minimization problems},
  booktitle    = {Optimization},
  editor       = {Fletcher, R.},
  publisher    = {Academic Press},
  address      = {London},
  pages        = {283--298},
  year         = {1969}
}

@article{10,
  author       = {Rockafellar, R. T.},
  title        = {Augmented {L}agrangians and applications of the proximal point algorithm in convex programming},
  journal      = {Mathematics of Operations Research},
  volume       = {1},
  number       = {2},
  pages        = {97--116},
  year         = {1976}
}

@article{11,
  author       = {He, B. and Ma, F. and Yuan, X.},
  title        = {Optimal proximal augmented {L}agrangian method and its application to full {J}acobian splitting for multi-block separable convex minimization problems},
  journal      = {IMA Journal of Numerical Analysis},
  volume       = {40},
  number       = {2},
  pages        = {1188--1216},
  year         = {2020}
}

@article{12,
  author       = {Yang, J. and Yuan, X.},
  title        = {Linearized augmented {L}agrangian and alternating direction methods for nuclear norm minimization},
  journal      = {Mathematics of Computation},
  volume       = {82},
  number       = {281},
  pages        = {301--329},
  year         = {2013}
}

@misc{13,
  author       = {He, B. and Yuan, X.},
  title        = {Balanced augmented {L}agrangian method for convex programming},
  howpublished = {arXiv:2108.08554},
  year         = {2021}
}

@article{14,
  author       = {Xu, S.},
  title        = {A dual-primal balanced augmented {L}agrangian method for linearly constrained convex programming},
  journal      = {Journal of Applied Mathematics and Computing},
  volume       = {69},
  number       = {1},
  pages        = {1015--1035},
  year         = {2023}
}

@article{16,
  author       = {Xu, Y.},
  title        = {Accelerated first-order primal-dual proximal methods for linearly constrained composite convex programming},
  journal      = {SIAM Journal on Optimization},
  volume       = {27},
  number       = {3},
  pages        = {1459--1484},
  year         = {2017}
}

@article{17,
  author       = {Chambolle, A. and Pock, T.},
  title        = {A first-order primal-dual algorithm for convex problems with applications to imaging},
  journal      = {Journal of Mathematical Imaging and Vision},
  volume       = {40},
  number       = {1},
  pages        = {120--145},
  year         = {2011}
}

@article{20,
  author       = {Ke, Y.-F. and Ma, C.-F.},
  title        = {An accelerated augmented {L}agrangian method for linearly constrained convex programming with the rate of convergence {$O(1/k^2)$}},
  journal      = {Applied Mathematics-A Journal of Chinese Universities},
  volume       = {32},
  number       = {1},
  pages        = {117--126},
  year         = {2017}
}

@article{22,
  author       = {He, X. and Hu, R. and Fang, Y.-P.},
  title        = {Fast primal-dual algorithm via dynamical system for a linearly constrained convex optimization problem},
  journal      = {Automatica},
  volume       = {146},
  pages        = {110547},
  year         = {2022}
}

@article{25,
  author       = {Zhang, T. and Xia, Y. and Li, S.},
  title        = {{$O(1/k^2)$} convergence rates of (dual-primal) balanced augmented {L}agrangian methods for linearly constrained convex programming},
  journal      = {Numerical Algorithms},
  volume       = {98},
  number       = {1},
  pages        = {325--345},
  year         = {2025}
}

@book{26,
  author       = {Bauschke, H. H. and Combettes, P. L.},
  title        = {Convex Analysis and Monotone Operator Theory in {H}ilbert Spaces},
  edition      = {2nd},
  series       = {CMS Books in Mathematics},
  publisher    = {Springer},
  address      = {Cham},
  year         = {2017}
}

@article{27,
  author       = {Teboulle, M.},
  title        = {A simplified view of first order methods for optimization},
  journal      = {Mathematical Programming},
  volume       = {170},
  number       = {1},
  pages        = {67--96},
  year         = {2018}
}

@article{28,
  author       = {Attouch, H. and Chbani, Z. and Peypouquet, J. and Redont, P.},
  title        = {Fast convergence of inertial dynamics and algorithms with asymptotic vanishing viscosity},
  journal      = {Mathematical Programming},
  volume       = {168},
  number       = {1--2},
  pages        = {123--175},
  year         = {2018}
}

@article{29,
  author       = {Chang, X. and Xu, L. and Cao, J.},
  title        = {A splitting preconditioned primal-dual algorithm with interpolation and extrapolation for bilinear saddle point problem},
  journal      = {Numerical Algorithms},
  volume       = {100},
  number       = {3},
  pages        = {937--962},
  year         = {2025}
}

@article{30,
  author       = {O'Donoghue, B. and Cand{\`e}s, E. J.},
  title        = {Adaptive restart for accelerated gradient schemes},
  journal      = {Foundations of Computational Mathematics},
  volume       = {15},
  number       = {3},
  pages        = {715--732},
  year         = {2015}
}

@article{31,
  author       = {Zhu, T.-T. and Fang, Y.-P. and Hu, R.},
  title        = {Fast primal-dual algorithm with {T}ikhonov regularization for a linear equality constrained convex optimization problem},
  journal      = {Numerical Algorithms},
  volume       = {101},
  number       = {1},
  pages        = {393--422},
  year         = {2026}
}

@article{32,
  author       = {Beck, A. and Teboulle, M.},
  title        = {A fast iterative shrinkage-thresholding algorithm for linear inverse problems},
  journal      = {SIAM Journal on Imaging Sciences},
  volume       = {2},
  number       = {1},
  pages        = {183--202},
  year         = {2009}
}

@article{Luo2022PrimalDualFlow,
  author       = {Luo, H.},
  title        = {A primal-dual flow for affine constrained convex optimization},
  journal      = {ESAIM: Control, Optimisation and Calculus of Variations},
  volume       = {28},
  pages        = {33},
  year         = {2022}
}

@article{HeHuFang2022TimeScaling,
  author       = {He, X. and Hu, R. and Fang, Y.-P.},
  title        = {{``Second-Order Primal'' + ``First-Order Dual''} dynamical systems with time scaling for linear equality constrained convex optimization problems},
  journal      = {IEEE Transactions on Automatic Control},
  volume       = {67},
  number       = {8},
  pages        = {4377--4383},
  year         = {2022}
}

@article{BotNguyen2021,
  author       = {Bo{\c{t}}, R. I. and Nguyen, D.-K.},
  title        = {Improved convergence rates and trajectory convergence for primal-dual dynamical systems with vanishing damping},
  journal      = {Journal of Differential Equations},
  volume       = {303},
  pages        = {369--406},
  year         = {2021}
}

@article{HulettNguyen2023,
  author       = {Hulett, D. A. and Nguyen, D.-K.},
  title        = {Time rescaling of a primal-dual dynamical system with asymptotically vanishing damping},
  journal      = {Applied Mathematics \& Optimization},
  volume       = {88},
  number       = {2},
  pages        = {27},
  year         = {2023}
}

@article{ZengLeiChen2023,
  author       = {Zeng, X. and Lei, J. and Chen, J.},
  title        = {Dynamical primal-dual {N}esterov accelerated method and its application to network optimization},
  journal      = {IEEE Transactions on Automatic Control},
  volume       = {68},
  number       = {3},
  pages        = {1760--1767},
  year         = {2023}
}

@article{ZhaoEtAl2023Mirror,
  author       = {Zhao, Y. and Liao, X. and He, X. and Zhou, M. and Li, C.},
  title        = {Accelerated primal-dual mirror dynamics for centralized and distributed constrained convex optimization problems},
  journal      = {Journal of Machine Learning Research},
  volume       = {24},
  number       = {343},
  pages        = {1--59},
  year         = {2023},
}

@article{ZhaoEtAl2024Projection,
  author       = {Zhao, Y. and He, X. and Zhou, M. and Huang, T.},
  title        = {Accelerated primal-dual projection neurodynamic approach with time scaling for linear and set constrained convex optimization problems},
  journal      = {IEEE/CAA Journal of Automatica Sinica},
  volume       = {11},
  number       = {6},
  pages        = {1485--1498},
  year         = {2024}
}

@article{AttouchEtAl2022,
  author       = {Attouch, H. and Chbani, Z. and Fadili, J. and Riahi, H.},
  title        = {Fast convergence of dynamical {ADMM} via time scaling of damped inertial dynamics},
  journal      = {Journal of Optimization Theory and Applications},
  volume       = {193},
  number       = {1--3},
  pages        = {704--736},
  year         = {2022}
}

@inproceedings{DingJovanovic2019,
  author       = {Ding, D. and Jovanovi{\'c}, M. R.},
  title        = {Global exponential stability of primal-dual gradient flow dynamics based on the proximal augmented {L}agrangian},
  booktitle    = {Proceedings of the 2019 American Control Conference (ACC)},
  pages        = {3414--3419},
  year         = {2019}
}

@article{TangQuLi2020,
  author       = {Tang, Y. and Qu, G. and Li, N.},
  title        = {Semi-global exponential stability of augmented primal-dual gradient dynamics for constrained convex optimization},
  journal      = {Systems \& Control Letters},
  volume       = {144},
  pages        = {104754},
  year         = {2020}
}

@article{WangEtAl2021,
  author       = {Wang, Z. and Wei, W. and Zhao, C. and Ma, Z. and Zheng, Z. and Zhang, Y. and Liu, F.},
  title        = {Exponential stability of partial primal-dual gradient dynamics with nonsmooth objective functions},
  journal      = {Automatica},
  volume       = {129},
  pages        = {109585},
  year         = {2021}
}

@article{LiangWangYin2019,
  author       = {Liang, S. and Wang, L. Y. and Yin, G.},
  title        = {Exponential convergence of distributed primal-dual convex optimization algorithm without strong convexity},
  journal      = {Automatica},
  volume       = {105},
  pages        = {298--306},
  year         = {2019}
}

@misc{GoldsteinEtAl2015Adaptive,
  author       = {Goldstein, T. and Li, M. and Yuan, X. and Esser, E. and Baraniuk, R.},
  title        = {Adaptive primal-dual hybrid gradient methods for saddle-point problems},
  howpublished = {arXiv:1305.0546v2},
  year         = {2015}
}

@article{HeHuFang2021Inertial,
  author       = {He, X. and Hu, R. and Fang, Y.-P.},
  title        = {Convergence rates of inertial primal-dual dynamical methods for separable convex optimization problems},
  journal      = {SIAM Journal on Control and Optimization},
  volume       = {59},
  number       = {5},
  pages        = {3278--3301},
  year         = {2021}
}
\end{document}